\documentclass[preprint,12pt]{elsarticle}
\usepackage{lmodern}
\usepackage[margin=22mm]{geometry}
\usepackage{amsmath,amssymb}
\usepackage{graphicx}
\usepackage{float}
\usepackage{booktabs}
\usepackage{multirow}
\usepackage{subcaption}
\usepackage{listings}
\usepackage{algorithm}
\usepackage{algpseudocode}
\usepackage{xcolor}
\usepackage[hidelinks]{hyperref}
\newcommand{\plannedfigure}[3]{%
  \IfFileExists{#1}{\includegraphics[width=\linewidth]{#1}}{%
    \fbox{\parbox[c][#2][c]{0.94\linewidth}{\centering
      \textit{Figure to be inserted}\par\medskip
      #3\par\medskip\small\texttt{\detokenize{#1}}}}}}

\journal{Transportation Engineering}
\begin{document}
\begin{frontmatter}

\title{SUMO-MP: An Open, Unified, and Extensible Framework for Max-Pressure Traffic Signal Control}

\author[aff1]{Chaopeng Tan\corref{cor1}}
\ead{chaopeng.tan@tu-dresden.de}
\author[aff1]{Qiongdan Hu}
\ead{qiongdan.hu@tu-dresden.de}
\author[aff1]{Meng Wang}
\ead{meng.wang@tu-dresden.de}
\cortext[cor1]{Corresponding author.}
\affiliation[aff1]{organization={Chair of Traffic Process Automation, Dresden University of Technology},
            addressline={Hettnerstra{\ss}e 3},
            city={Dresden},
            postcode={01069},
            country={Germany}}

\begin{abstract}
Max-pressure (MP) traffic signal control has evolved into a broad family of methods that share a common mathematical foundation while differing in their operational implementation. This study presents SUMO-MP, an open-source Python package that translates this shared foundation into a unified and extensible framework for Simulation of Urban MObility (SUMO), a microscopic traffic simulator. Through automatic logical network construction and configurable control components, SUMO-MP streamlines both the deployment of existing MP methods and the development of new formulations within a common simulation environment. A benchmark comprising 111 simulation runs across three real-world networks shows how operational modeling choices affect control performance. On a network with 28 signalized intersections, logical network construction reduces delay for connected-vehicle travel-time-based MP (CV-MP) by 43.1\% relative to a physical-edge-based implementation, while effective service estimation reduces delay for link-length-weighted queue-based MP (WQ-MP) by 27.6\% relative to nominal service estimation. The framework also supports composing existing control mechanisms, as illustrated by a multimodal controller that reduces bus and tram delays by 43.8\% and 63.1\%, respectively, compared with unweighted CV-MP while maintaining comparable overall vehicle delay. Together with its openly available benchmark suite, SUMO-MP establishes a shared research infrastructure for reproducible evaluation and methodological advancement in MP traffic signal control.
\end{abstract}


\end{frontmatter}

\section{Introduction}
\label{sec:introduction}

Max-pressure (MP) control has become a prominent approach to adaptive traffic signal control, combining decentralized decision-making with theoretical guarantees of network queue stability under admissible traffic demand \cite{wongpiromsarn2012distributed,varaiya2013max,levin2023review}. Whereas the original formulation allocates intersection service according to upstream--downstream queue differences, subsequent studies have enriched traffic state representations with spatial vehicle distributions \cite{li2019position} and temporal measures of congestion \cite{mercader2020travel,liu2022delay}, while connected vehicle data have further expanded how traffic conditions can be observed and characterized \cite{cao2020queue,tan2026cvmp}. Other extensions have incorporated finite road storage \cite{gregoire2015capacity}, practical signal timing constraints \cite{anderson2018cycle,levin2020cyclic}, multimodal traffic priorities \cite{ahmed2024occ,tan2027transitmp}, and adaptive decision timescales \cite{tan2026timescales}. Together, these studies form a diverse family of controllers built upon the common principle of allocating service according to movement pressure.

The operational performance of MP control depends on how this principle is translated into a working traffic signal controller. For example, an intersection approach in a microscopic simulation network often consists of several consecutive road segments reflecting changes in lane geometry, so the spatial unit over which traffic states are aggregated directly affects movement pressure \cite{varaiya2013max,li2019position}. Similarly, realizable movement service depends on prevailing traffic conditions: a left-turning vehicle waiting at the head of a shared lane can prevent following through vehicles from discharging even under a green indication \cite{gregoire2015capacity,zoabi2026enhanced}. The temporal organization of signal decisions also affects deliverable service through the trade-off between decision frequency and phase-switching losses \cite{anderson2018cycle,wang2022switching,tan2026timescales}. These examples illustrate how the mathematical formulation of MP control interacts with microscopic traffic dynamics.

Because these operational mechanisms strongly influence control outcomes, their implementation is central to reproducible MP research. A shared implementation allows researchers to examine how alternative representations of the same traffic conditions affect performance and how individual mechanisms interact within a controller. The common mathematical structure across MP methods makes it possible to organize these mechanisms as reusable software components. Releasing the implementation alongside its experimental scenarios and configurations supports reproducible evaluation \cite{riehl2025reproducibility} and promotes methodological development in line with the Findable, Accessible, Interoperable, and Reusable (FAIR) principles for research software \cite{barker2022fair}.

Open-source simulation platforms offer a practical environment for building such research infrastructure. Simulation of Urban MObility (SUMO) provides a widely used microscopic representation of traffic dynamics and signal operations \cite{lopez2018sumo}. Control frameworks such as LibSignal \cite{mei2024libsignal} and \texttt{sumoITScontrol} \cite{riehl2026sumoitscontrol}, along with benchmark suites such as RESCO \cite{ault2021resco}, support comparative studies across signal control paradigms. A complementary opportunity lies in exploiting the mathematical structure shared within a specific family of controllers. For MP control, a unified framework allows different formulations to be expressed through configurable components and evaluated within one simulation environment, linking reproducible benchmarking directly with methodological development.

This study presents SUMO-MP, an open-source Python package that implements this concept in SUMO. By establishing a direct correspondence between the mathematical components of MP control and modular software interfaces, SUMO-MP enables researchers to deploy existing MP methods across different road networks and construct new formulations by modifying or combining individual components. An accompanying benchmark suite provides a common experimental basis for evaluating these capabilities.

The main contributions of this study are threefold:

\begin{itemize}
    \item \textbf{A unified mathematical framework for MP control.} The framework identifies the common mathematical structure underlying diverse MP methods and represents their distinctive mechanisms as configurable components, providing a systematic foundation for analyzing existing formulations and developing new ones.
    \item \textbf{An open-source and extensible software implementation.} SUMO-MP translates the unified formulation into a modular Python package. Automatic logical network construction simplifies deployment on existing SUMO scenarios, while standardized interfaces allow researchers to develop and test individual control mechanisms within a shared simulation environment.
    \item \textbf{A reproducible benchmarking environment.} A benchmark of 111 simulation runs on three real-world networks evaluates how modeling choices influence control performance and how existing mechanisms can be composed for different operational objectives. The accompanying benchmark repository supports exact reproduction of the reported experiments and further comparative studies.
\end{itemize}

The remainder of this paper is organized as follows. Section~\ref{sec:framework} presents the unified mathematical framework. Section~\ref{sec:software} describes its software implementation and extension interfaces. Section~\ref{sec:benchmarking} reports the benchmark experiments. Section~\ref{sec:discussion} discusses implications for reproducible MP research and directions for future development, and Section~\ref{sec:conclusions} concludes the paper.

\section{Unified Max-Pressure Control Framework}
\label{sec:framework}

The unified framework represents different MP methods as alternative specifications of a common control problem. Starting from the principle of allocating intersection service according to movement pressure, this section establishes a mathematical formulation through which individual control mechanisms can be specified and combined.

\subsection{Unified MP formulation}
\label{sec:unified_mp}

Consider an urban road network comprising a set of logical links $\mathcal{L}$ and a set of signalized intersections $\mathcal{N}$. A logical link represents a directional road section over which traffic states are aggregated and may span multiple consecutive physical road segments. A movement $(i,j)$ represents the transition of vehicles from logical link $i$ to logical link $j$. For each intersection $n\in\mathcal{N}$, let $\mathcal{M}_n$ denote the set of signal-controlled movements and $\mathcal{P}_n$ the set of candidate signal phases, each defining a combination of movement service permissions.

The core principle of MP control is to allocate intersection service according to the difference between upstream and downstream traffic states, weighted by the service capability of each candidate phase \cite{wongpiromsarn2012distributed,varaiya2013max}. Within the unified framework, a control action consists of a signal phase $p$ and an execution interval $T$, which specifies the duration until the next control decision and includes any required signal clearance. Given a nonempty set of admissible actions $\mathcal{A}_n(t)$, the control decision at time $t$ is formulated as
\begin{equation}
\label{eq:unified_mp}
\begin{aligned}
&(p_n^*(t),T_n^*(t))\in\arg\max_{(p,T)\in\mathcal{A}_n(t)}\\
&\quad\sum_{(i,j)\in\mathcal{M}_n}
\frac{\mu_{ij}^{p}(t,\bar{T}_n(t))}{N_{ij}^{\delta}}
\left[1-\frac{I_{ij}^{p}(t)}{\bar{T}_n(t)}\right]^+
W_{ij}^{p}(t,T),
\end{aligned}
\end{equation}
where $(p_n^*(t),T_n^*(t))$ is a maximizing phase--interval pair at intersection $n$ and time $t$. The quantity $W_{ij}^{p}(t,T)$ denotes the movement pressure associated with candidate action $(p,T)$, and $\mu_{ij}^{p}(t,\bar{T}_n(t))$ is the estimated service rate of movement $(i,j)$ under phase $p$. The number of physical approach lanes serving the movement is denoted by $N_{ij}$, with $\delta=0$ and $\delta=1$ selecting total-service and lane-average weighting, respectively. The equivalent service loss incurred during the transition to phase $p$ is denoted by $I_{ij}^{p}(t)$, and $[z]^+=\max\{z,0\}$ denotes the nonnegative part of a real scalar $z$. The objective sums movement pressures weighted by the estimated service rate and the effective fraction of the interval available for service.

The planned decision interval $\bar{T}_n(t)$ provides a common horizon for evaluating the service capabilities of candidate phases. Each candidate phase is paired with an execution interval $T$ governed by the operational constraints encoded in $\mathcal{A}_n(t)$, as detailed in Section~\ref{sec:decision_timescales}.

Movement pressure characterizes the relative demand for service by comparing the upstream traffic state with the expected downstream traffic state:
\begin{equation}
\label{eq:unified_pressure}
W_{ij}^{p}(t,T)=\left[Q_{ij}^{\mathrm{u}}(t)-\sum_{k\in\mathcal{D}_j}r_{ij,jk}^{p}(t,T)Q_{jk\mid ij}^{\mathrm{d}}(t)\right]^+,
\end{equation}
where $Q_{ij}^{\mathrm{u}}(t)$ denotes the upstream state of movement $(i,j)$, and $Q_{jk\mid ij}^{\mathrm{d}}(t)$ denotes the downstream state of onward movement $(j,k)$ evaluated for target movement $(i,j)$. The set $\mathcal{D}_j$ contains the accessible onward links $k$ from link $j$, including a virtual terminal destination with zero traffic state where applicable. The weighted downstream sum represents the expected congestion encountered after leaving link $i$, and the positive-part operator retains nonnegative pressures.

The turning proportion $r_{ij,jk}^{p}(t,T)$ represents the estimated fraction of traffic proceeding toward link $k$ after entering link $j$. Depending on the estimation method, this proportion may describe the aggregate turning distribution of link $j$ or condition on the incoming movement $(i,j)$, and may further depend on the candidate control action when estimated from vehicles expected to discharge during the execution interval.

Upstream and downstream traffic states share a common vehicle-level representation:
\begin{equation}
\label{eq:unified_state}
Q_{ab\mid ij}^{\sigma}(t)=\sum_{v\in\mathcal{V}_{ab}^{\mathrm{obs},\sigma}(t)}a_{v\mid ij}^{\sigma}(t)f_v^{\sigma}(t),\qquad \sigma\in\{\mathrm{u},\mathrm{d}\},
\end{equation}
where $(a,b)$ denotes the movement on which the state is evaluated, $\sigma\in\{\mathrm{u},\mathrm{d}\}$ indicates its upstream or downstream role, and $\mathcal{V}_{ab}^{\mathrm{obs},\sigma}(t)$ is the set of observed and eligible vehicles. Each vehicle $v$ contributes a state value $f_v^{\sigma}(t)$, scaled by its priority weight $a_{v\mid ij}^{\sigma}(t)$ for target movement $(i,j)$. Retaining the target-movement index $(i,j)$ accommodates priority weighting schemes that depend on upstream traffic composition. The upstream state in Eq.~\eqref{eq:unified_pressure} uses the shorthand $Q_{ij}^{\mathrm{u}}(t)=Q_{ij\mid ij}^{\mathrm{u}}(t)$.

\begin{figure}[t]
\centering
{\includegraphics[width=\linewidth]{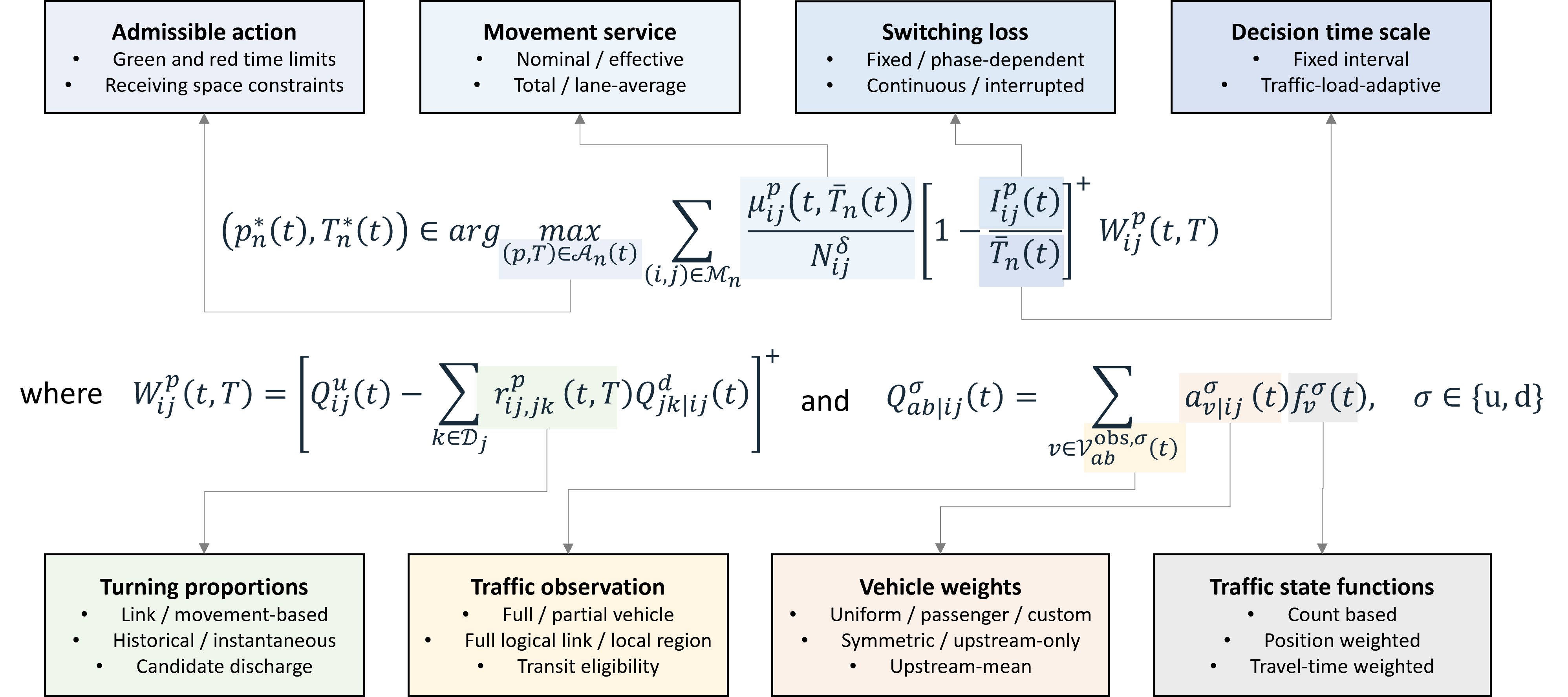}}
\caption{Unified MP formulation and representative specifications of its constituent components.}
\label{fig:unified_framework}
\end{figure}

Equations~\eqref{eq:unified_mp}--\eqref{eq:unified_state} establish the mathematical foundation of the unified framework. Alternative MP formulations arise by specifying how traffic observations are translated into movement pressures and how these pressures are evaluated against the service offered by candidate control actions. Figure~\ref{fig:unified_framework} summarizes the resulting framework, with its constituent mechanisms detailed in the following subsections.

\subsection{Traffic state and pressure representation}
\label{sec:pressure_formulation}

Movement pressure depends on how traffic conditions are represented on upstream and downstream links. Within the unified framework, the traffic state in Eq.~\eqref{eq:unified_state} is governed by which vehicles enter the observation set and how each vehicle is weighted. Turning proportions then link these states across successive movements to form the pressure in Eq.~\eqref{eq:unified_pressure}.

\subsubsection{Traffic observations}

Let $\mathcal{V}_{ij}(t)$ denote the set of vehicles traveling on link $i$ toward link $j$ at time $t$. The subset contributing to the upstream or downstream traffic state is defined as
\[
\mathcal{V}_{ij}^{\mathrm{obs},\sigma}(t)
=\{v\in\mathcal{V}_{ij}(t):b_v^\sigma(t)=1\},
\]
where $\sigma\in\{\mathrm{u},\mathrm{d}\}$ distinguishes upstream and downstream states. The binary inclusion indicator $b_v^\sigma(t)$ is given by
\[
b_v^\sigma(t)=
\chi_v(t)\mathbb{I}\{X_v(t)\in\mathcal{R}_i^\sigma\}
\beta_v^\sigma(t),
\]
where $\chi_v(t)\in\{0,1\}$ indicates whether vehicle $v$ is observed, $X_v(t)$ denotes its longitudinal position on logical link $i$, and $\mathcal{R}_i^\sigma$ is the observation region. The indicator $\beta_v^\sigma(t)\in\{0,1\}$ specifies whether the vehicle is eligible to contribute to the traffic state, and $\mathbb{I}\{\cdot\}$ equals one if its condition holds and zero otherwise. A vehicle contributes only when all three conditions hold.

Under full observation, $\chi_v(t)=1$ for all vehicles, whereas partial observation relies on a subset of vehicles such as connected vehicles \cite{cao2020queue}. Vehicle eligibility can be specified independently of sensing availability to accommodate operational objectives such as public transport priority (Section~\ref{sec:multimodal}).

Each logical link has a longitudinal coordinate following the direction of travel, with its origin ($X=0$) at the upstream end of its first constituent physical edge. The logical-link length $L_i$ equals the sum of the lengths of its constituent physical edges, so $X=L_i$ lies at the downstream end of the last edge. Vehicle positions on physical edges are mapped to this coordinate using the cumulative length of preceding edges. For a signalized approach terminating at a stop line, $X=L_i$ corresponds to the stop line; for a receiving link originating at a signalized intersection, $X=0$ lies at its entrance. Vehicles entering through an intermediate branch retain the same spatial reference.

The observation region specifies the spatial extent over which traffic states are evaluated. Let $L_i^{\mathrm{u}},L_i^{\mathrm{d}}\in(0,L_i]$ denote the upstream and downstream observation lengths, respectively. The corresponding regions are
\[
\mathcal{R}_i^{\mathrm{u}}=[L_i-L_i^{\mathrm{u}},L_i],
\qquad
\mathcal{R}_i^{\mathrm{d}}=[0,L_i^{\mathrm{d}}].
\]
Setting $L_i^{\mathrm{u}}=L_i^{\mathrm{d}}=L_i$ yields full-link observation, whereas shorter observation lengths concentrate upstream states on vehicles approaching the stop line and downstream states on vehicles near the receiving-link entrance.

Within each observation region, vehicle position is expressed as $x_v^\sigma(t)=X_v(t)-\inf\mathcal{R}_i^\sigma$, placing the local origin at the upstream boundary of the region. Let $u_v(t)$ denote vehicle speed, $\tau_v^\sigma(t)$ the elapsed travel time since entering the observation region (or being first observed within it), and $\tau_i^{0,\sigma}$ the free-flow travel time of that region. These quantities provide the spatial and temporal references for evaluating vehicle state functions, while service estimation and other network-level computations retain the underlying logical and physical network representations.

\subsubsection{Upstream and downstream state functions}

The vehicle state function determines how each observed vehicle contributes to the traffic state in Eq.~\eqref{eq:unified_state}. Existing MP formulations characterize traffic accumulation and congestion through vehicle counts, spatial distributions, travel times, and delays \cite{varaiya2013max,li2019position,mercader2020travel,liu2022delay,tan2026cvmp}.

The unified framework permits separate state functions for upstream and downstream traffic conditions. Table~\ref{tab:state_functions} summarizes representative functions, where $u_0$ denotes the speed threshold for identifying halted vehicles. For a downstream movement $(j,k)$, these functions are evaluated using the attributes of link $j$.

\begin{table}[t]
\centering
\caption{Representative vehicle state functions in the unified MP framework, evaluated for an observed vehicle $v$ on link $i$.}
\label{tab:state_functions}
\begin{tabular}{lll}
\toprule
State representation & $f_v^{\mathrm{u}}(t)$ & $f_v^{\mathrm{d}}(t)$ \\
\midrule
Vehicle count & $1$ & $1$ \\
Halted-vehicle count & $\mathbb{I}\{u_v(t)\leq u_0\}$ & $\mathbb{I}\{u_v(t)\leq u_0\}$ \\
Vehicle density & $1/L_i^{\mathrm{u}}$ & $1/L_i^{\mathrm{d}}$ \\
Halted-vehicle density & $\mathbb{I}\{u_v(t)\leq u_0\}/L_i^{\mathrm{u}}$ & $\mathbb{I}\{u_v(t)\leq u_0\}/L_i^{\mathrm{d}}$ \\
Position-weighted state & $x_v^{\mathrm{u}}(t)/L_i^{\mathrm{u}}$ & $1-x_v^{\mathrm{d}}(t)/L_i^{\mathrm{d}}$ \\
Travel-time-weighted state & $\tau_v^{\mathrm{u}}(t)/\tau_i^{0,\mathrm{u}}$ & $\tau_v^{\mathrm{d}}(t)/\tau_i^{0,\mathrm{d}}$ \\
\bottomrule
\end{tabular}
\end{table}

Conventional queue-based MP (Q-MP) assigns a unit contribution to each vehicle, while halted-vehicle queue-based MP (Halt-Q-MP) restricts this count to stopped or nearly stationary traffic. Normalizing vehicle counts by observation length yields the density-based representation used in link-length-weighted Q-MP (WQ-MP).

Position-weighted MP (PW-MP) captures the spatial distribution of vehicles within each observation region \cite{li2019position}. Vehicles closer to the stop line receive larger upstream weights because of their proximity to the point of service, whereas vehicles closer to the receiving-link entrance receive larger downstream weights because of their potential to impede entering traffic.

Travel-time-based representations characterize traffic conditions through individual vehicles' temporal experience. In connected-vehicle travel-time-based MP (CV-MP), each vehicle contributes its elapsed travel time normalized by the free-flow travel time of the observation region \cite{tan2026cvmp}, so vehicles experiencing prolonged delays exert greater influence on movement pressure.

Independent specification of upstream and downstream state functions allows MP controllers to emphasize different aspects of traffic conditions using commensurate state magnitudes. These functions can be paired with different observation regions and vehicle priority weights, including those used in transit-prioritized MP formulations \cite{tan2027transitmp}.

\subsubsection{Turning proportions and movement pressure}

Turning proportions connect the traffic state of a movement to those of its onward movements, accounting for how discharging traffic distributes across the downstream network \cite{varaiya2013max,zoabi2026enhanced}. This distribution can be characterized at the link level or conditioned on the incoming movement, and in the latter case can further account for vehicles expected to discharge under a candidate control action.

These estimation approaches share a common normalization. Let $C_{ij,jk}^{p}(t,T)$ denote the nonnegative observed vehicle count or estimated vehicle mass associated with onward movement $(j,k)$ when evaluating movement $(i,j)$. For $\mathcal{D}_j\neq\varnothing$, the turning proportion is given by
\begin{equation}
\label{eq:turning_normalization}
r_{ij,jk}^{p}(t,T)=
\begin{cases}
\displaystyle
\frac{C_{ij,jk}^{p}(t,T)}
{\sum_{l\in\mathcal{D}_j}C_{ij,jl}^{p}(t,T)},
& \sum_{l\in\mathcal{D}_j}C_{ij,jl}^{p}(t,T)>0,\\
r_{ij,jk}^{\mathrm{ref}}(t), & \text{otherwise},
\end{cases}
\end{equation}
where $l$ indexes the accessible onward links in $\mathcal{D}_j$. The reference proportion $r_{ij,jk}^{\mathrm{ref}}(t)$ provides a fallback when the sample is empty, drawn from historical observations or uniform allocation across accessible destinations. Normalization ensures nonnegative proportions summing to one over $\mathcal{D}_j$.

Alternative turning estimation methods are expressed through the definition of $C_{ij,jk}^{p}(t,T)$:
\[
C_{ij,jk}^{p}(t,T)=
\begin{cases}
A_{jk}^{\mathrm{obs}}(t;H_r), & \text{link, historical},\\
N_{jk}^{\mathrm{obs}}(t), & \text{link, instantaneous},\\
A_{ij,jk}^{\mathrm{obs}}(t;H_r), & \text{movement, historical},\\
N_{ij,jk}^{\mathrm{obs}}(t), & \text{movement, instantaneous},\\
D_{ij,jk}^{p}(t,T), & \text{movement, discharge-based}.
\end{cases}
\]

\textit{Historical estimation} characterizes turning behavior from observed vehicle entries over a rolling window $H_r$. Link-based estimation uses the number of vehicles entering link $j$ toward destination $k$, denoted by $A_{jk}^{\mathrm{obs}}(t;H_r)$, whereas movement-based estimation conditions on incoming movement $(i,j)$, yielding $A_{ij,jk}^{\mathrm{obs}}(t;H_r)$.

\textit{Instantaneous estimation} uses the current distribution of observed vehicles and their intended routes. At the link level, $N_{jk}^{\mathrm{obs}}(t)$ counts vehicles currently traveling on link $j$ toward link $k$; at the movement level, $N_{ij,jk}^{\mathrm{obs}}(t)$ counts vehicles on link $i$ with successive movement intentions $(i,j)$ and $(j,k)$.

\textit{Discharge-based estimation} characterizes turning behavior among the vehicles expected to enter the downstream link under a candidate control action. The estimated vehicle mass $D_{ij,jk}^{p}(t,T)$ represents vehicles that can proceed from link $i$ to link $j$ during phase $p$ and execution interval $T$ and subsequently travel toward link $k$, computed from vehicle positions, movement intentions, and candidate lane service budgets. Historical proportions supplement this estimate when onward route intentions are unavailable.

\begin{figure}[t]
\centering
{\includegraphics[width=0.8\linewidth]{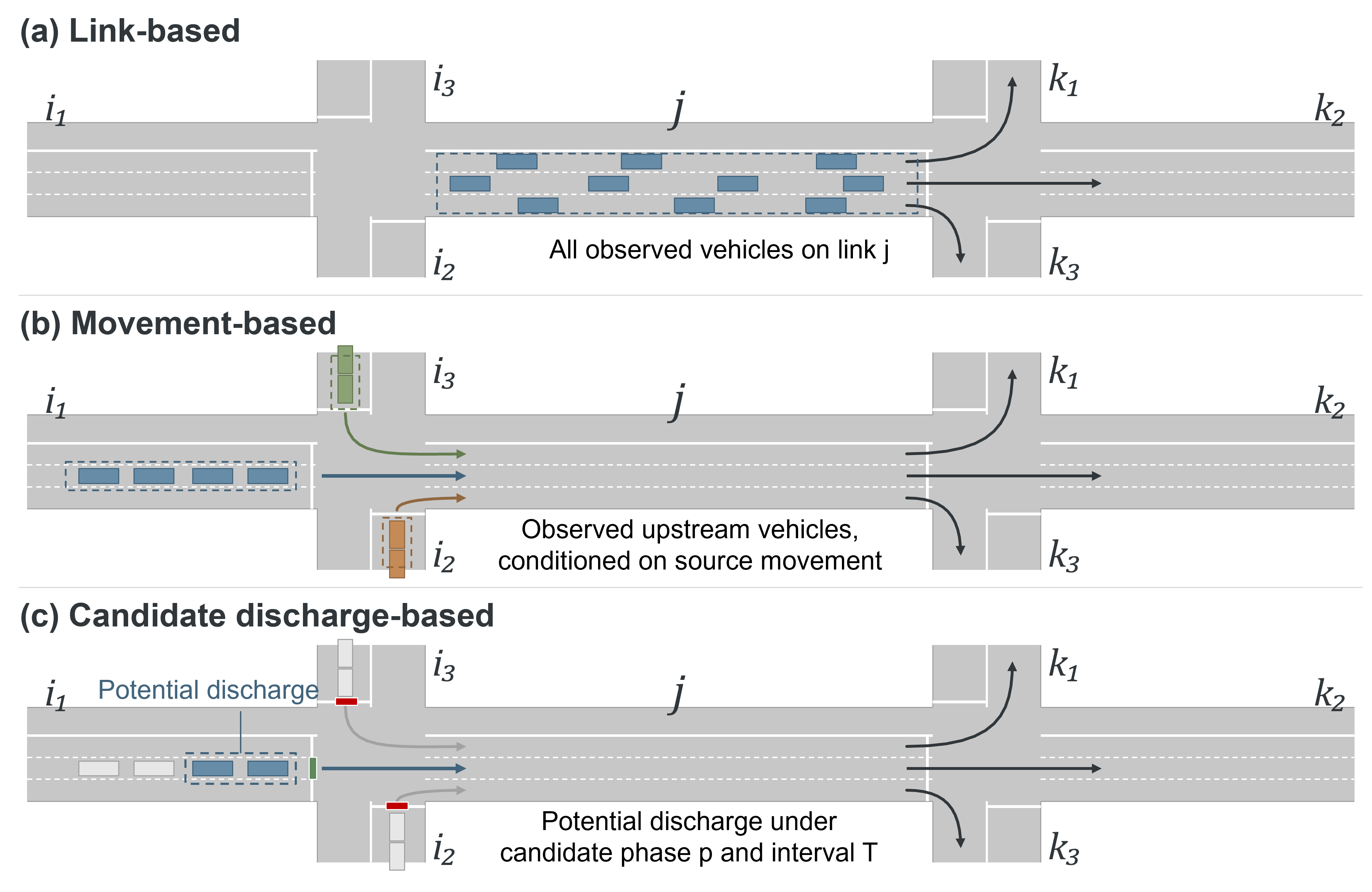}}
\caption{Alternative representations of turning proportions in MP control: (a) link-based, (b) movement-conditioned, and (c) candidate discharge-based distributions.}
\label{fig:turning_representations}
\end{figure}

Figure~\ref{fig:turning_representations} contrasts these representations: link-based estimation captures the aggregate distribution on the receiving link, movement-based estimation isolates traffic associated with a specific incoming movement, and discharge-based estimation ties that distribution to the service offered by a candidate control action. Substituting the resulting proportions into Eq.~\eqref{eq:unified_pressure} yields the downstream contribution to movement pressure; prespecified turning proportions are also accommodated when prior information is available.

\subsection{Movement service and phase evaluation}
\label{sec:service_formulation}

While movement pressure characterizes relative demand for service, the movement service rate determines how much demand a candidate phase can serve. Discharge capability depends on both physical road infrastructure and prevailing traffic conditions \cite{varaiya2013max,gregoire2015capacity,zoabi2026enhanced}. The unified framework represents this relationship through nominal service rates and dynamic adjustments for effective service, which are then combined with effective service durations in phase evaluation.

\subsubsection{Nominal service rates}

The nominal service rate represents the baseline discharge capability of a movement under a given signal phase. Although traffic states are aggregated over logical links, discharge occurs through physical lanes at the intersection. The nominal service rate of movement $(i,j)$ under phase $p$ is defined as
\begin{equation}
\label{eq:nominal_service}
\mu_{ij}^{p,0}=\sum_{\ell\in\mathcal{L}_{ij}^{\mathrm{a}}}c_{\ell}\alpha_{\ell,ij}\gamma_{\ell,ij}^{p},
\end{equation}
where the superscript $0$ denotes nominal service (in vehicles per second). The set $\mathcal{L}_{ij}^{\mathrm{a}}$ contains the physical approach lanes serving movement $(i,j)$, $c_{\ell}$ is the saturation flow rate of lane $\ell$, $\alpha_{\ell,ij}\in[0,1]$ is the fraction of lane capacity allocated to movement $(i,j)$, and $\gamma_{\ell,ij}^{p}\in[0,1]$ captures the service permission under phase $p$.

A dedicated lane assigns its full capacity to its sole movement, whereas a shared lane distributes capacity across its accessible movements $\mathcal{M}_{\ell}$ such that
\[
\sum_{(i,j)\in\mathcal{M}_{\ell}}\alpha_{\ell,ij}=1.
\]
The factor $\gamma_{\ell,ij}^{p}$ distinguishes protected and permissive service, with zero assigned to movements facing red. Equation~\eqref{eq:nominal_service} constructs nominal service rates directly from lane capacities and signal permissions; alternatively, pre-calibrated movement-level service rates can be supplied directly.

\subsubsection{Effective service rates}

Realizable discharge varies with prevailing traffic conditions. For example, a movement with a green indication may experience reduced discharge when its approach lane is blocked by a vehicle waiting for another movement, or when limited space on a receiving lane restricts entering flow. The effective service model accounts for these conditions by dynamically adjusting nominal service rates through four modular mechanisms.

\paragraph{Head-vehicle adjustment}
The movement intention of the first vehicle in a shared lane governs which movement can initially discharge. Let $m_{\ell}^{\mathrm{h}}(t)$ denote the intended movement of the observed head vehicle on lane $\ell$. The head-adjusted lane allocation factor $\alpha_{\ell,ij}^{\mathrm{h}}(t)$ is updated as
\[
\alpha_{\ell,ij}^{\mathrm{h}}(t)=
\begin{cases}
\mathbb{I}\{m_{\ell}^{\mathrm{h}}(t)=(i,j)\}, & \text{head movement known},\\
0, & \text{no serviceable head on an observed lane},\\
\alpha_{\ell,ij}, & \text{head information unavailable}.
\end{cases}
\]
When the head movement is known, lane capacity is assigned to that movement and evaluated under its signal permission. An observed lane with no serviceable head vehicle contributes zero service, whereas lanes without head information retain their nominal allocation. Substituting the updated lane allocations and head-applicable service factors into Eq.~\eqref{eq:nominal_service} yields the head-adjusted service rate $\mu_{ij}^{p,\mathrm{h}}(t)$.

\paragraph{Vehicle-class permission adjustment}
When vehicle classes have different lane permissions, the service capability of a movement depends on its vehicle composition; for instance, a dedicated bus lane increases service capability for buses but not for passenger cars.

Let $S_{ij,c}(t)$ denote the upstream state contribution of vehicle class $c$ used for service allocation, with total
\[
S_{ij}(t)=\sum_c S_{ij,c}(t),
\]
and let $\mu_{ij,c}^{p,0}$ denote the nominal service rate accessible to class $c$ under phase $p$. The class-adjusted service rate is given by
\[
\mu_{ij}^{p,\mathrm{c}}(t)=
\begin{cases}
\displaystyle\sum_c\frac{S_{ij,c}(t)}{S_{ij}(t)}\mu_{ij,c}^{p,0}, & S_{ij}(t)>0,\\
\mu_{ij}^{p,0}, & S_{ij}(t)=0.
\end{cases}
\]
This expression weights class-accessible nominal capacities by each class's share of the upstream state, reverting to $\mu_{ij}^{p,0}$ when $S_{ij}(t)=0$. Class contributions are computed from upstream vehicle states, incorporating individual priority weights under symmetric and upstream-only weighting and unit weights under upstream-mean weighting (Section~\ref{sec:multimodal}). When head-vehicle information is available, lane service estimates are further refined using the head vehicle's class and legal lane connections.

\paragraph{Discharge feedback correction}
Observed vehicle discharge reflects the service rate actually achieved under prevailing traffic conditions and can be used to adjust service estimates at the level of individual lane-to-lane connections.

Let $e$ denote a physical lane-to-lane connection, $m(e)$ its logical movement, and $b(e)$ its receiving lane. The allocated connection service rate $\nu_e^{p}(t)$, obtained after applicable lane and vehicle-class adjustments, is updated as
\[
\bar{\nu}_e^{p}(t)=\min\{\nu_e^{p}(t),\hat{\nu}_e(t)\},
\]
where $\bar{\nu}_e^p(t)$ is the feedback-adjusted rate and $\hat{\nu}_e(t)$ is the service rate estimated from observed vehicle crossings and effective green exposure during periods with queued demand. When no valid feedback estimate is available, the allocated rate $\nu_e^{p}(t)$ is retained.

\paragraph{Downstream receiving-space correction}
Discharge through an intersection also depends on available storage on receiving lanes, particularly when multiple incoming connections share a single receiving lane.

Let
\[
G_{ij}^{p}(t)=[\bar{T}_n(t)-I_{ij}^{p}(t)]^+
\]
denote the effective green duration available to movement $(i,j)$ within the planned decision interval, and let $B_b(t)$ denote the available storage of receiving lane $b$ (in vehicles), estimated from its usable length, jam density, and observed queue tail. The potential inflow into receiving lane $b$ under candidate phase $p$ is
\[
F_b^{p}(t)=\sum_{e:b(e)=b}\bar{\nu}_e^{p}(t)G_{m(e)}^{p}(t),
\]
where $G_{m(e)}^p(t)$ is the effective green duration of the movement associated with connection $e$. A common scaling factor $\zeta_b^p(t)$ is then applied to all connections feeding receiving lane $b$:
\[
\zeta_b^{p}(t)=
\begin{cases}
\displaystyle\min\left\{1,\frac{B_b(t)}{F_b^{p}(t)}\right\}, & F_b^{p}(t)>0,\\
1, & F_b^{p}(t)=0,
\end{cases}
\]
which scales down estimated service whenever potential inflow exceeds available receiving space.

Aggregating the adjusted connection rates yields the effective service rate of movement $(i,j)$:
\begin{equation}
\label{eq:effective_service}
\mu_{ij}^{p,\mathrm{e}}(t,\bar{T}_n(t))=\sum_{e:m(e)=(i,j)}\zeta_{b(e)}^{p}(t)\bar{\nu}_e^{p}(t)\mathbb{I}\{G_{ij}^{p}(t)>0\}.
\end{equation}
The indicator excludes movements with zero effective green duration. The effective rate $\mu_{ij}^{p,\mathrm{e}}$ combines all enabled corrections; when feedback or receiving-space correction is inactive, the allocated rate or a unit scaling factor is retained, respectively.

\subsubsection{Service weighting and switching loss}

The movement service rate in Eq.~\eqref{eq:unified_mp} follows from the selected service model:
\[
\mu_{ij}^{p}(t,\bar{T}_n(t))=
\begin{cases}
\mu_{ij}^{p,0}, & \text{nominal service},\\
\mu_{ij}^{p,\mathrm{h}}(t), & \text{head-adjusted service},\\
\mu_{ij}^{p,\mathrm{e}}(t,\bar{T}_n(t)), & \text{effective service}.
\end{cases}
\]
Phase evaluation also depends on how movement service capability is weighted. Let $N_{ij}=|\mathcal{L}_{ij}^{\mathrm{a}}|$ denote the number of physical approach lanes serving movement $(i,j)$. The movement service weight is
\[
s_{ij}^{p}(t,\bar{T}_n(t))=\frac{\mu_{ij}^{p}(t,\bar{T}_n(t))}{N_{ij}^{\delta}},
\]
where $\delta=0$ weights movement pressure by total service capability and $\delta=1$ normalizes by lane count to use the average service rate per approach lane.

Service offered by a candidate phase further depends on the transition from the active phase, since signal clearance consumes part of the decision interval \cite{anderson2018cycle,tan2026timescales,wang2022switching}. Let $p_n^-(t)$ denote the active phase at intersection $n$, and let $\ell_n^q$ denote the equivalent service loss (in seconds) associated with departing phase $q\in\mathcal{P}_n$, calibrated from its yellow and red-clearance durations. The phase-scoring loss $I_n^{\mathrm{sel}}(t)$ can be set to a constant or derived from the departing-phase loss $\ell_n^{p_n^-(t)}$.

Under departure-based clearance, some movements retain uninterrupted service across a phase transition. Let $\mathcal{C}_n^p(t)$ denote the set of movements whose full target nominal service is maintained continuously when transitioning from $p_n^-(t)$ to phase $p$. The movement-specific service loss is then
\[
I_{ij}^{p}(t)=
\begin{cases}
0, & p=p_n^-(t)\text{ or }(i,j)\in\mathcal{C}_n^p(t),\\
I_n^{\mathrm{sel}}(t), & \text{otherwise},
\end{cases}
\]
yielding the effective service fraction over the planned decision interval
\[
\frac{G_{ij}^{p}(t)}{\bar{T}_n(t)}
=\left[1-\frac{I_{ij}^{p}(t)}{\bar{T}_n(t)}\right]^+,
\]
which distinguishes movements maintaining continuous service from those interrupted by clearance.

Combining movement pressure with the service weight and effective service fraction gives the phase score $J_n(p,T;t)$ for action $(p,T)$ at time $t$:
\begin{equation}
\label{eq:phase_score}
J_n(p,T;t)=\sum_{(i,j)\in\mathcal{M}_n}s_{ij}^{p}(t,\bar{T}_n(t))\frac{G_{ij}^{p}(t)}{\bar{T}_n(t)}W_{ij}^{p}(t,T).
\end{equation}
Equation~\eqref{eq:phase_score} matches the objective of Eq.~\eqref{eq:unified_mp}, evaluating candidate phases over the common planned horizon $\bar{T}_n(t)$. Section~\ref{sec:decision_timescales} details how this horizon and the admissible control actions are determined.

\subsection{Decision timescales and admissible control actions}
\label{sec:decision_timescales}

The decision timescale governs the trade-off between control responsiveness and phase-switching service losses. Following variable-timescale MP (VT-MP) \cite{tan2026timescales}, the unified framework allows the decision interval to adapt to local traffic load, while operational constraints determine the execution interval of each candidate phase.

\subsubsection{Local traffic load}

The local traffic load $\rho_n(t)$ is defined as the minimum nominal phase-time fraction required to serve the estimated movement arrival rates $\hat{\lambda}_{ij}(t)$:
\begin{equation}
\label{eq:local_load}
\begin{aligned}
\rho_n(t)=\min_{\{\theta_p\geq0\}}\quad & \sum_{p\in\mathcal{P}_n}\theta_p\\
\mathrm{s.t.}\quad & \sum_{p\in\mathcal{P}_n}\mu_{ij}^{p,0}\theta_p\geq\hat{\lambda}_{ij}(t),\quad\forall(i,j)\in\mathcal{M}_n.
\end{aligned}
\end{equation}
Here, $\theta_p$ denotes the nominal time fraction allocated to phase $p$, and $\hat{\lambda}_{ij}(t)$ is expressed in vehicles per second. The constraints ensure that nominal phase service covers each movement's arrival demand, with $\rho_n(t)=1$ marking the nominal capacity boundary. Arrival rates may be supplied externally or estimated from observed movement arrivals over a rolling window $H_\lambda$, with penetration-rate correction where available.

For networks with heterogeneous vehicle-class permissions, the constraints in Eq.~\eqref{eq:local_load} extend to class-specific demand and shared lane--movement resources:
\[
\begin{aligned}
&\sum_{p\in\mathcal{P}_n}\sum_{\ell\in\mathcal{L}_{ij}^{\mathrm{a}}}z_{\ell,ij,c}^{p}
\geq\hat{\lambda}_{ij,c}(t), &&\forall(i,j),c,\\
&\sum_{c:\mu_{\ell,ij,c}^{p,0}>0}
\frac{z_{\ell,ij,c}^{p}}{\mu_{\ell,ij,c}^{p,0}}\leq\theta_p,
&&\forall p,\ell,(i,j),
\end{aligned}
\]
where $\hat{\lambda}_{ij,c}(t)$ is the arrival rate of class $c$ on movement $(i,j)$, $\mu_{\ell,ij,c}^{p,0}$ is its nominal service rate on lane $\ell$ under phase $p$, and $z_{\ell,ij,c}^{p}$ is the allocated average flow (nonnegative for legally serviceable combinations and zero otherwise). The first constraint covers class-specific demand, while the second limits the combined service time of classes sharing a lane--movement resource.

\subsubsection{Fixed and variable decision intervals}

\begin{figure}[t]
\centering
\includegraphics[width=0.6\linewidth,trim=0 0 0 20bp,clip]{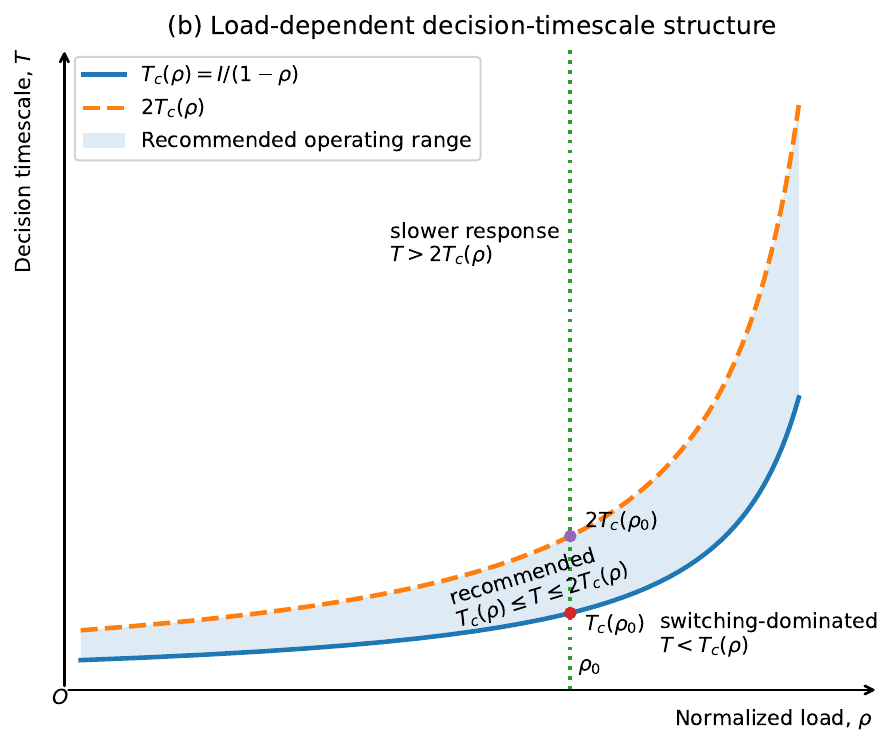}
\caption{Load-dependent decision timescale and performance-oriented operating range. Adapted from \cite{tan2026timescales}.}
\label{fig:load_timescale}
\end{figure}

VT-MP \cite{tan2026timescales} defines a critical decision interval $T^{\mathrm{c}}(\rho)=I/(1-\rho)$ for switching loss $I>0$ and subcritical traffic load $\rho<1$, with a performance-oriented operating range of $T^{\mathrm{c}}(\rho)<T\leq2T^{\mathrm{c}}(\rho)$ (Fig.~\ref{fig:load_timescale}). That study also establishes strong queue stability for asynchronous VT-MP with heterogeneous decision intervals under admissible-load and bounded-interval conditions.

% Source: original panel (b), Fig_method_timescale_structure_b.pdf, from the VT-MP study (Tan, 2026; tan2026timescales). The panel heading is cropped for standalone presentation.

Accordingly, the planned decision interval in the unified framework is defined as
\begin{equation}
\label{eq:planned_interval}
\bar{T}_n(t)=
\begin{cases}
T_n^0, & \text{fixed timescale},\\
\displaystyle\operatorname{clip}\left(\frac{\kappa I_n(t)}{1-\min\{\rho_n(t),\bar{\rho}\}},T_{\min},T_{\max}\right), & \text{variable timescale},
\end{cases}
\end{equation}
where $T_n^0$ is the prescribed fixed interval, $1<\kappa\leq2$ scales the load-dependent timescale relative to the critical interval before clipping, and $\bar{\rho}<1$ is the load cap keeping the denominator positive. The operator $\operatorname{clip}(x,a,b)=\min\{b,\max\{a,x\}\}$ bounds the interval within $[T_{\min},T_{\max}]$.

The intersection-level switching loss $I_n(t)$ used for timing is either prescribed or estimated from recently completed phase transitions. The planned interval is aligned to the control time grid and serves as the common horizon for phase evaluation.

\subsubsection{Admissible control actions}

The admissible action set specifies the feasible phase--interval pairs at each decision instant. Let $\mathcal{P}_n^{\mathrm{g}}(t)$ denote the set of phases satisfying applicable minimum ($g_n^{\min}$) and maximum ($g_n^{\max}$) green-duration requirements.

Following VT-MP \cite{tan2026timescales}, the execution interval can also be shortened according to downstream receiving capacity \cite{gregoire2015capacity}. For each candidate phase $p$, the longest storage-feasible interval is
\begin{equation}
\label{eq:storage_interval}
\begin{aligned}
T_n^{p,\mathrm{s}}(t)=\max_T\quad & T\\
\mathrm{s.t.}\quad & F_b^{p}(T,t)\leq B_b(t),\quad\forall b\in\mathcal{B}_n,\\
& T\in\mathcal{G}_n^p(t),
\end{aligned}
\end{equation}
where $\mathcal{B}_n$ is the set of receiving resources (links, movements, or lanes), $B_b(t)$ is the available storage of resource $b$ in vehicles, and $F_b^{p}(T,t)$ is the potential inflow over interval $T$ estimated from nominal service rates and effective service durations. The set $\mathcal{G}_n^p(t)$ contains grid-aligned intervals up to $\bar{T}_n(t)$ that satisfy clearance and minimum execution requirements.

Let $\mathcal{P}_n^{\mathrm{s}}(t)$ denote the phases admitting a storage-feasible interval. When storage correction is inactive, $T_n^{p,\mathrm{s}}(t)=\bar{T}_n(t)$. The candidate execution interval $T_n^p(t)$ starts from the storage-feasible interval and may be shortened further under the configured green-duration policy.

Operational priorities, such as maximum-red overrides, and additional phase filters define a priority-compatible set $\mathcal{P}_n^{\mathrm{r}}(t)$ among green- and storage-feasible phases. The admissible action set is then
\begin{equation}
\label{eq:admissible_actions}
\mathcal{A}_n(t)=
\{(p,T_n^p(t)):p\in
\mathcal{P}_n^{\mathrm{g}}(t)\cap\mathcal{P}_n^{\mathrm{s}}(t)\cap\mathcal{P}_n^{\mathrm{r}}(t)\},
\end{equation}
with operational fallback rules handling empty feasible sets. Following action selection in Eq.~\eqref{eq:unified_mp}, the local decision clock advances as $t_n^{k+1}=t_n^k+T_n^*(t_n^k)$, where $t_n^k$ is the $k$th local decision instant, enabling asynchronous control across intersections.

\subsection{Multimodal traffic control}
\label{sec:multimodal}

Multimodal MP control incorporates vehicle-specific priorities into intersection service allocation. Within the unified framework, these priorities enter through the vehicle weight $a_{v\mid ij}^{\sigma}(t)$ and eligibility indicator $\beta_v^\sigma(t)$, which determine how individual vehicles contribute to movement pressure.

\subsubsection{Vehicle priority weights}

Following occupancy-based and transit-prioritized MP formulations \cite{ahmed2024occ,tan2027transitmp,tan2026prioritymp}, the nonnegative vehicle priority $a_v(t)$ can be specified as
\[
a_v(t)=
\begin{cases}
1, & \text{uniform weighting},\\
o_v(t), & \text{passenger-based weighting},\\
w_{c_v}, & \text{vehicle-class-based weighting},\\
w_{h_v}, & \text{vehicle-type-based weighting},
\end{cases}
\]
where $o_v(t)$ denotes the passenger occupancy of vehicle $v$, and $w_{c_v},w_{h_v}\geq0$ are prescribed weights for its vehicle class $c_v$ and vehicle type $h_v$, respectively. Prescribed occupancies serve as proxies when real-time passenger counts are unavailable.

\subsubsection{Application of vehicle priority weights}

Vehicle priorities can be applied to upstream and downstream traffic states in three ways. Let $\bar{a}_{ij}(t)$ denote the mean priority of observed and eligible upstream vehicles of movement $(i,j)$:
\[
\bar{a}_{ij}(t)=
\begin{cases}
\displaystyle\frac{\sum_{v\in\mathcal{V}_{ij}^{\mathrm{obs},\mathrm{u}}(t)}a_v(t)}{|\mathcal{V}_{ij}^{\mathrm{obs},\mathrm{u}}(t)|}, & |\mathcal{V}_{ij}^{\mathrm{obs},\mathrm{u}}(t)|>0,\\
0, & \text{otherwise},
\end{cases}
\]
where $|\mathcal{V}_{ij}^{\mathrm{obs},\mathrm{u}}(t)|$ is the number of such vehicles, with $\bar{a}_{ij}(t)=0$ when the set is empty. The priority weights in Eq.~\eqref{eq:unified_state} are then defined as
\[
\bigl(a_{v\mid ij}^{\mathrm{u}}(t),a_{v\mid ij}^{\mathrm{d}}(t)\bigr)=
\begin{cases}
\bigl(a_v(t),a_v(t)\bigr), & \text{symmetric weighting},\\
\bigl(a_v(t),1\bigr), & \text{upstream-only weighting},\\
\bigl(\bar{a}_{ij}(t),\bar{a}_{ij}(t)\bigr), & \text{upstream-mean weighting}.
\end{cases}
\]
As shown in Fig.~\ref{fig:multimodal_representation}(a), symmetric weighting applies individual priorities to both traffic states, upstream-only weighting prioritizes vehicles seeking discharge against the unweighted downstream state, and upstream-mean weighting scales movement pressure by the mean priority of its upstream vehicles.

\subsubsection{Transit eligibility}

A transit vehicle approaching an intersection may still need to serve a stop before it can benefit from a green signal. Following Priority-MP and Transit-MP \cite{tan2026prioritymp,tan2027transitmp}, transit eligibility accounts for whether individual vehicles are ready to receive intersection service.

Let $s_v(t)\in\{0,1\}$ denote stop readiness, equal to one when no scheduled stop remains during the current logical-link visit (or when an optional departure-anticipation condition is met) and zero otherwise. The upstream eligibility indicator is defined as
\[
\beta_v^{\mathrm{u}}(t)
=s_v(t)\mathbb{I}\{D_v(t)\leq D_v^{\max}(t)\},
\qquad
D_v^{\max}(t)=
\begin{cases}
+\infty, & \text{no distance limit},\\
D_0, & \text{fixed distance},\\
\eta_v u_{\ell(v,t)}^{\max} H_{\mathrm{tr}}, & \text{horizon-based distance},
\end{cases}
\]
where $D_v(t)$ denotes the remaining distance to the controlled stop line along the intended route and $D_v^{\max}(t)$ is the eligibility distance threshold. Here, $D_0$ is a fixed distance limit, $\eta_v>0$ is a scaling factor, $\ell(v,t)$ is the current lane of vehicle $v$, $u_{\ell(v,t)}^{\max}$ is its speed limit, and $H_{\mathrm{tr}}$ is the lookahead horizon. A transit vehicle governed by this policy is eligible when both stop-readiness and distance conditions hold; for vehicles not subject to transit eligibility restrictions, $\beta_v^{\mathrm{u}}(t)=1$, while downstream eligibility defaults to $\beta_v^{\mathrm{d}}(t)=1$ unless separate downstream exclusions are configured.

\begin{figure}[t]
\centering
{\includegraphics[width=0.8\linewidth]{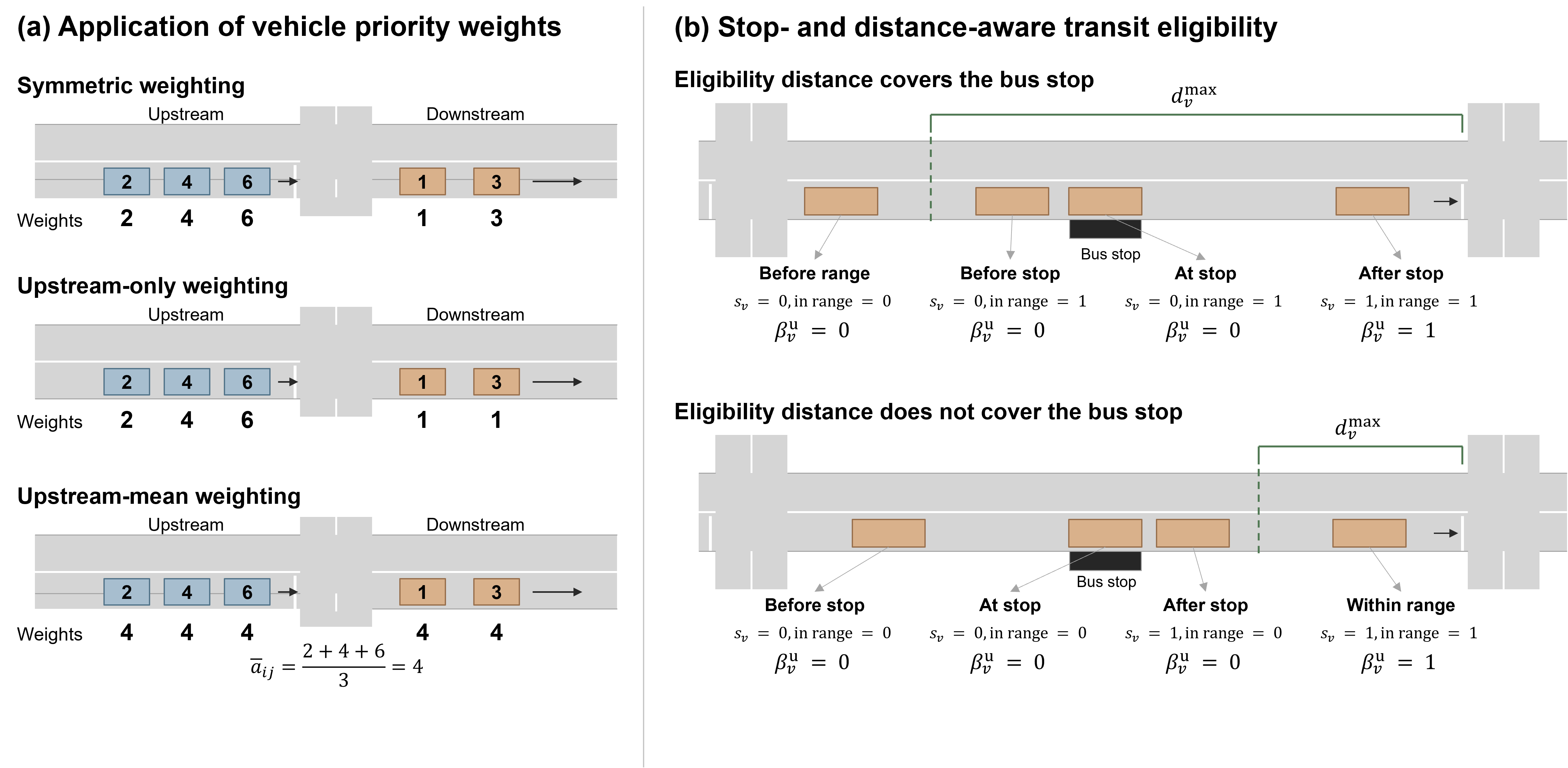}}
\caption{Multimodal traffic representation: (a) application of vehicle priority weights and (b) stop-aware and distance-based transit eligibility.}
\label{fig:multimodal_representation}
\end{figure}

Figure~\ref{fig:multimodal_representation}(b) illustrates how stop readiness and distance jointly govern transit eligibility. Under full-link observation, elapsed travel time continues to accumulate from the start of the logical-link visit (or first observation within it), including time spent at stops, while eligibility independently determines whether the vehicle contributes to movement pressure.

Table~\ref{tab:mp_configurations} summarizes representative MP formulations expressed within the unified framework, where general eligibility denotes the absence of mode-specific eligibility restrictions. The listed service and timing models can be combined with alternative pressure representations, forming the basis of the modular software design presented in Section~\ref{sec:software}.

\begin{table}[t]
\centering
\caption{Representative MP configurations within the unified framework. Occupancy-based MP (OCC) \cite{ahmed2024occ} and its stop-aware extension (eOCC) use inverse-length density normalization and nonnegative pressure.}
\label{tab:mp_configurations}
\small
\setlength{\tabcolsep}{3pt}
\begin{tabular}{@{}llllll@{}}
\toprule
Method & State function & Weighting & Eligibility & Service & Timescale \\
\midrule
Q-MP & Count & Uniform & General & Nominal & Fixed \\
Halt-Q-MP & Halted count & Uniform & General & Nominal & Fixed \\
WQ-MP & Density & Uniform & General & Nominal & Fixed \\
PW-MP & Position & Uniform & General & Effective & Fixed \\
CV-MP & Travel time & Uniform & General & Effective & Fixed \\
OCC & Density & Upstream-mean & General & Configurable & Fixed \\
eOCC & Density & Upstream-mean & Stop-aware & Configurable & Fixed \\
Transit-MP & Travel time & Upstream-only & Stop-aware & Configurable & Fixed \\
VT-MP & Configurable & Configurable & Configurable & Configurable & Variable \\
\bottomrule
\end{tabular}
\end{table}

\section{SUMO-MP: Software Design and Implementation}
\label{sec:software}

SUMO-MP translates the unified mathematical framework of Section~\ref{sec:framework} into an open-source Python package for microscopic traffic simulation in SUMO \cite{lopez2018sumo}. Its modular architecture establishes a direct correspondence between the mathematical components of MP control and their computational implementations.

\subsection{Modular software architecture}
\label{sec:software_architecture}

\begin{figure}[t]
\centering
{\includegraphics[width=0.95\linewidth]{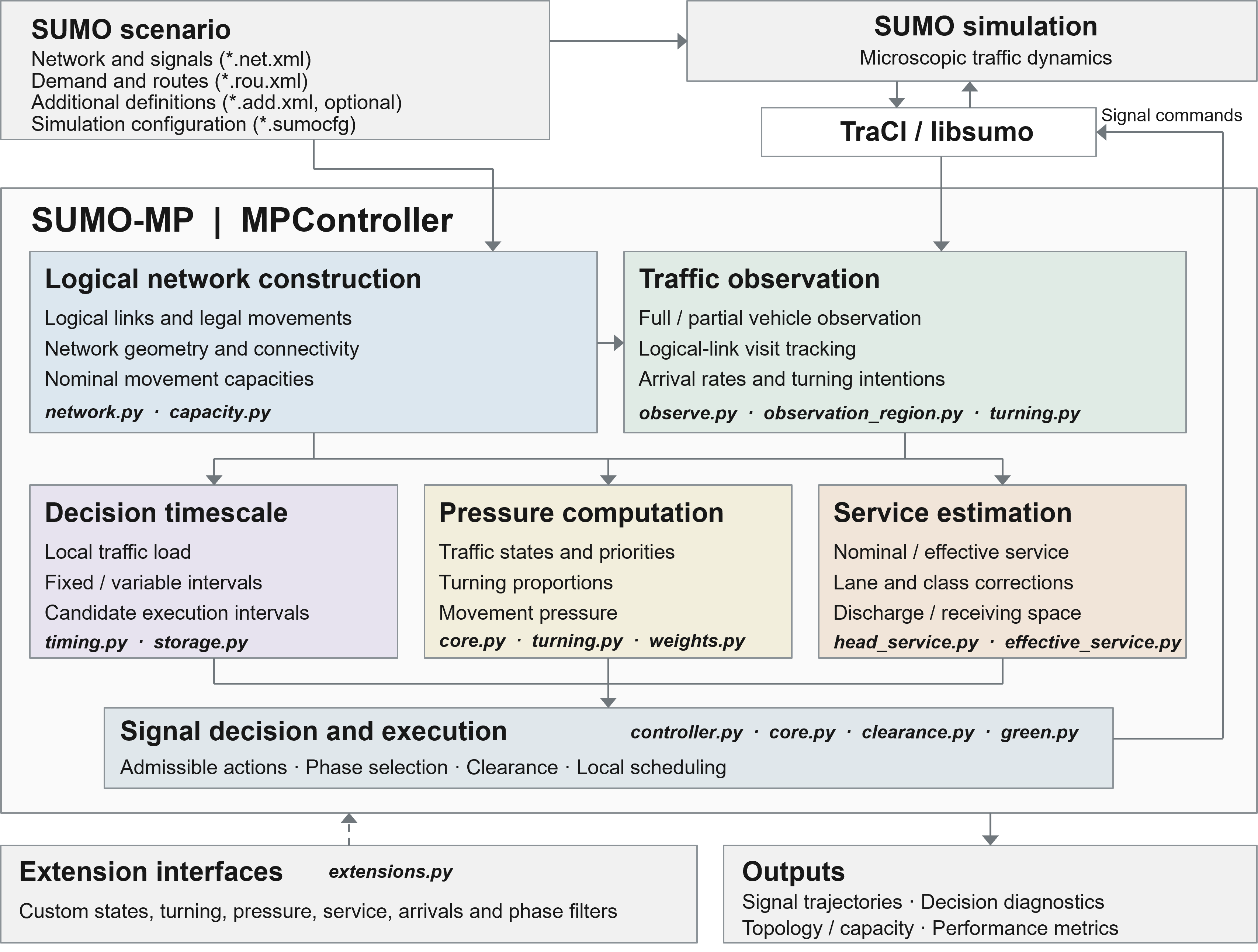}}
\caption{Modular software architecture and closed-loop information flow of SUMO-MP.}
\label{fig:software_architecture}
\end{figure}

Figure~\ref{fig:software_architecture} illustrates the architecture of SUMO-MP. The central \texttt{MPController} class coordinates six core modules and manages their interaction with SUMO. A controller is instantiated from an existing SUMO scenario and a configuration of the MP components introduced in Section~\ref{sec:framework}.

The logical network construction module builds the spatial units for traffic-state aggregation and their movement connectivity. Using this representation, the traffic observation module tracks vehicles and maintains the statistics required for control. The pressure computation module converts these observations into movement pressures, while the service estimation module evaluates the discharge capability of candidate phases. The decision-timescale module computes the planned interval under the configured timing strategy, and the signal decision and execution module integrates these outputs to select and enact control actions.

The logical network and nominal service models are initialized once before simulation begins. During simulation, traffic observations update continuously and control decisions fire according to each intersection's local decision clock, with executed signal changes shaping subsequent traffic evolution in a closed loop.

Because these modules share a common simulation layer, individual control components can be configured or extended without altering the rest of the controller. SUMO-MP interfaces with SUMO through the Traffic Control Interface (TraCI) \cite{wegener2008traci} or \texttt{libsumo}, supporting both standalone execution and integration into an externally managed simulation loop for co-simulation with complementary strategies such as dynamic routing.

\subsection{Logical network construction}
\label{sec:logical_network}

The spatial units used for traffic-state aggregation directly affect movement pressure. In SUMO, a continuous road section is often segmented into multiple physical edges to represent changes in road geometry or lane layout. A short widening segment immediately upstream of an intersection, for instance, may contain only a small fraction of approaching vehicles. SUMO-MP automatically aggregates consecutive physical edges into logical links so that traffic states reflect accumulation across the full road section.

Construction begins from the physical network and its lane-to-lane connections, which define legal edge continuations subject to vehicle-class permissions. Consecutive edges are merged when they form an unambiguous continuation with compatible road attributes, while signalized junctions and other operational boundaries are preserved to maintain network structure.

\begin{figure}[t]
\centering
{\includegraphics[width=0.95\linewidth]{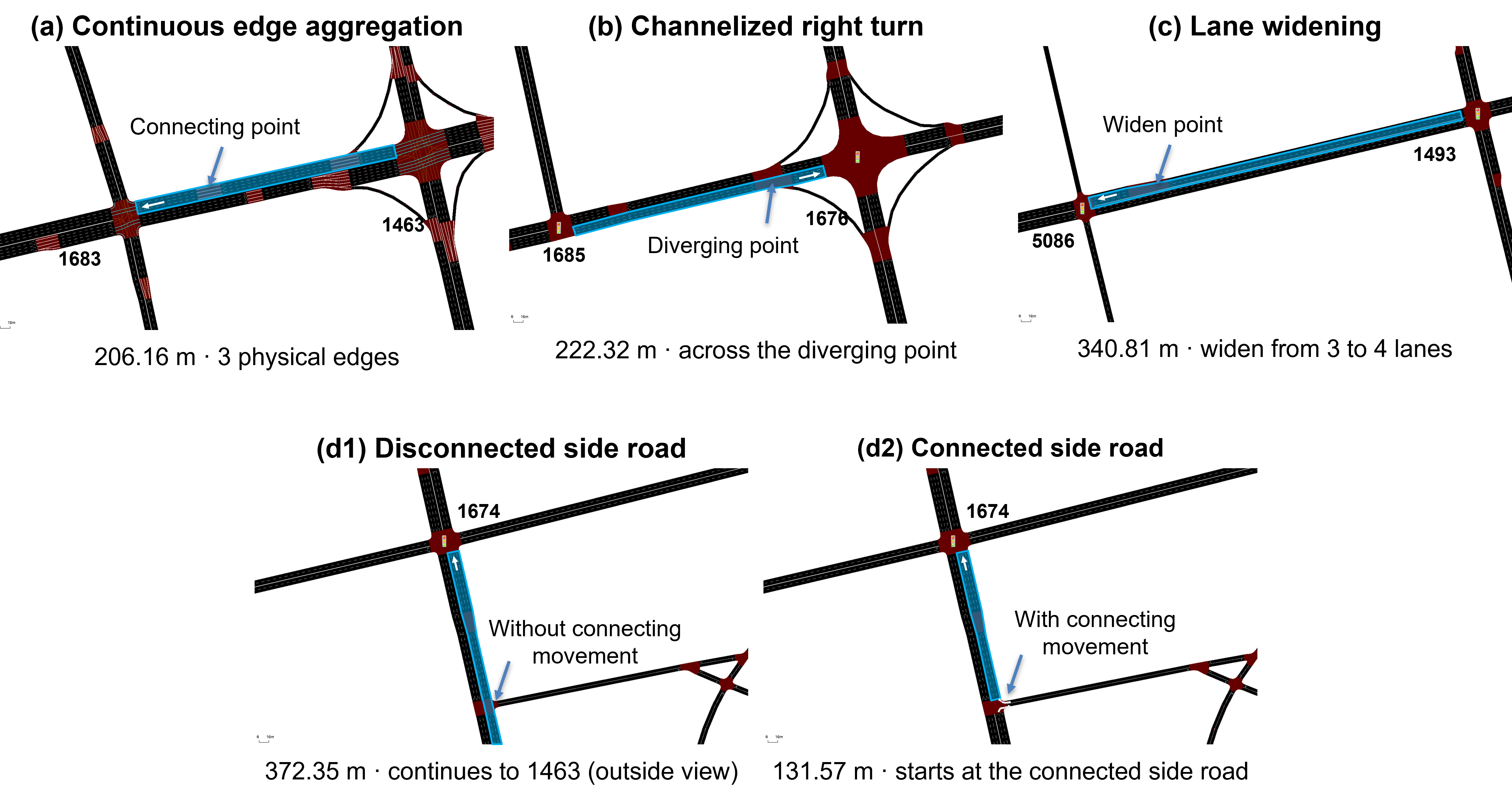}}
\caption{Representative examples of logical network construction in SUMO: (a) continuous road segments, (b) channelized turning lanes, (c) lane widening, and (d) branch roads.}
\label{fig:logical_examples}
\end{figure}

Figure~\ref{fig:logical_examples} illustrates representative cases. Geometric segmentation and lane-count changes are absorbed into a single logical link, whereas channelized turning lanes are identified from connectivity and turning geometry so that their turning movements remain distinct. Where minor branches join an otherwise continuous road section, their legal entry and exit connections are preserved in the logical movement graph.

A subsequent refinement step extends overly short links adjacent to signalized intersections whenever suitable continuations exist, improving the spatial representation of intersection approaches while respecting physical connectivity and operational boundaries. Ambiguous continuations retain their original boundaries.

The resulting logical network stores the edge-to-link mapping and cumulative longitudinal offsets that define the coordinate system in Section~\ref{sec:pressure_formulation}. Link lengths and free-flow travel times are derived from constituent edges, while movement connectivity follows the underlying lane connections. This design allows traffic states to be aggregated over logical links while movement service is evaluated on physical lanes, and the resulting structure can be audited via an exported topology report.

\subsection{Traffic observation and control implementation}
\label{sec:control_implementation}

SUMO-MP tracks vehicle observations throughout the simulation and triggers signal decisions according to each intersection's local clock. Vehicle tracking maps physical-edge positions onto logical-link coordinates and maintains elapsed travel times over each logical-link visit. Intended movements are determined from the first logical exit along each vehicle's route, including exits via intermediate branches, while rolling entry records and current route intentions support arrival and turning estimation.

Vehicle events are updated at every simulation step, whereas traffic states for pressure evaluation are assembled only when control decisions are due. Under strict partial observation, all control modules rely exclusively on the configured subset of observed vehicles.

At each local decision instant, the controller computes the planned decision interval and evaluates candidate phases using the configured pressure and service models. When storage correction is enabled, candidate execution intervals are adjusted for downstream receiving conditions; if discharge-based turning estimation is active, turning proportions and movement pressures are updated using the adjusted intervals before phase reselection. Final execution intervals also enforce applicable green-duration constraints.

\begin{figure}[t]
\centering
{\includegraphics[width=0.8\linewidth]{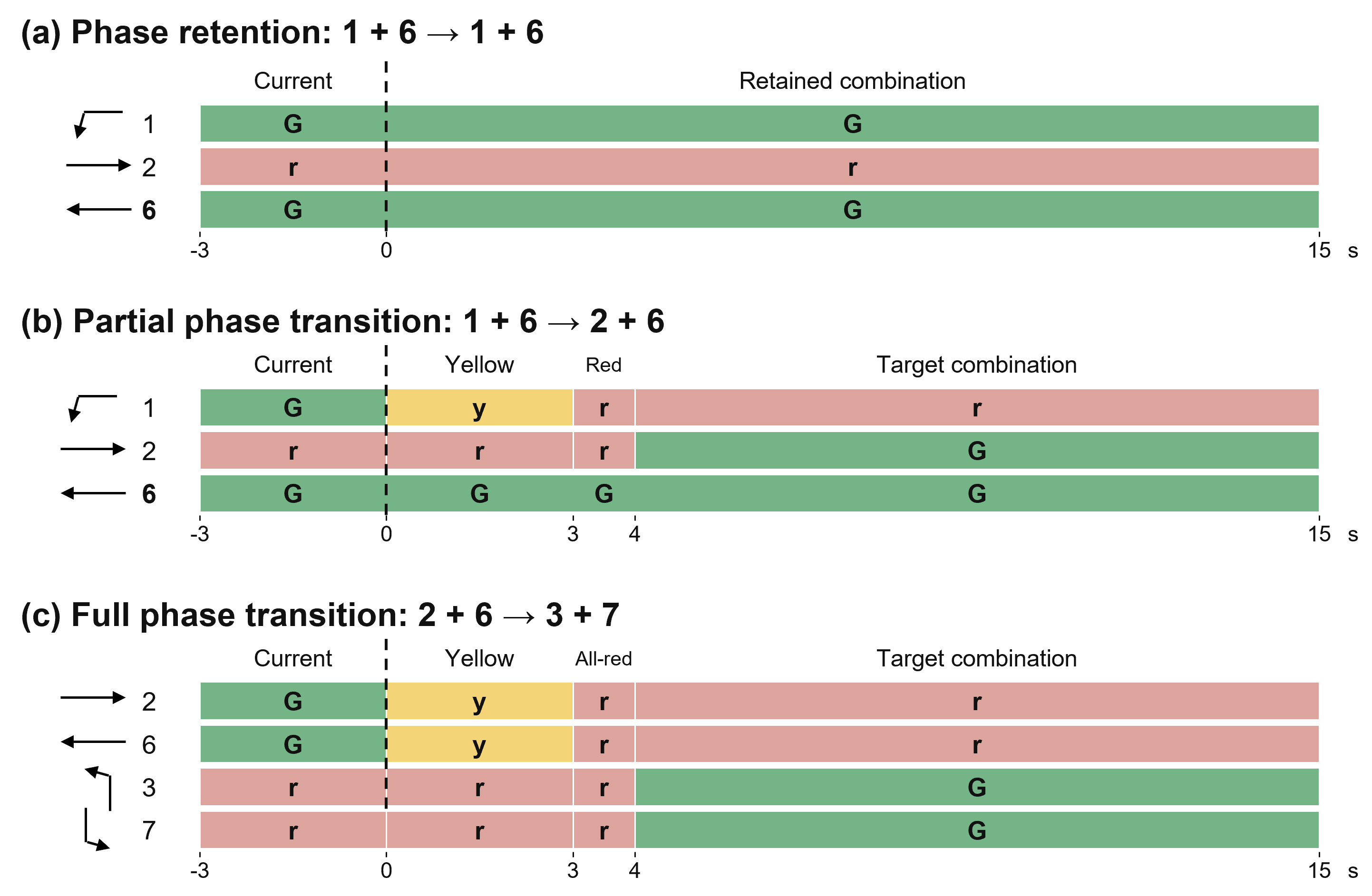}}
\caption{Representative signal transition sequences in SUMO-MP: (a) phase retention, (b) partial phase transition, and (c) full phase transition. Each phase is represented by its concurrently served movement IDs. The decision interval is 15~s, with 3~s of yellow and 1~s of red clearance when required.}
\label{fig:signal_transition}
\end{figure}

Signal execution translates each selected phase into physical signal indications. Figure~\ref{fig:signal_transition} illustrates three representative cases under departure-based clearance. Phase retention leaves active indications unchanged. During a partial transition, compatible movements retain green while departing movements undergo clearance, as shown for movement~6 in Fig.~\ref{fig:signal_transition}(b). During a full transition, all previously served movements clear before the target phase activates. Direct transitions occur when all existing service permissions remain active, and intersection-wide clearance is also supported. Applicable clearance durations are included within the executed decision interval.

Algorithm~\ref{alg:closed_loop} summarizes the closed-loop workflow. Independent intersection clocks enable asynchronous signal control, while static precomputation, batched vehicle subscriptions, incremental rolling statistics, and local-load caching reduce repeated runtime overhead. Control can also be scoped to selected intersections and time windows, with optional warm-up periods and handover back to the base signal program.

\begin{algorithm}[t]
\caption{Closed-loop MP control in SUMO-MP}
\label{alg:closed_loop}
\small
\begin{algorithmic}[1]
\Require SUMO scenario and controller configuration
\Ensure Executed signal trajectories and diagnostic records
\State Construct logical network and nominal phase--service models
\State Initialize observation records and local signal states
\While{simulation is running}
    \State Update vehicle observations and rolling statistics
    \State Update discharge records where enabled and advance signal transitions
    \State Identify intersections due for control
    \If{control decisions are due}
        \State Construct shared traffic states and turning estimates
        \For{each due intersection $n$}
            \State Determine the planned decision interval
            \State Estimate movement pressures and phase-dependent service rates
            \State Evaluate candidate phases and select an initial phase
            \If{storage correction is enabled}
                \State Determine storage-constrained candidate intervals
                \State Update discharge-based pressures where applicable
                \State Reselect the phase subject to storage feasibility and fallback rules
            \EndIf
            \State Finalize the execution interval under green-duration constraints
            \State Schedule signal execution and the next decision
            \State Record configured decision diagnostics
        \EndFor
    \EndIf
    \State Advance SUMO by one simulation step
\EndWhile
\end{algorithmic}
\end{algorithm}

\subsection{Software usage, extensibility, and reproducibility}
\label{sec:software_usage}

SUMO-MP is distributed as an open-source Python package under the Eclipse Public License 2.0, with source code and documentation hosted on GitHub (\url{https://github.com/TANCP1995/SUMO-MP}) and versioned releases archived on Zenodo (\url{https://doi.org/10.5281/zenodo.24838006}). The current release, v1.0.8, requires Python~3.10 or later and an existing SUMO installation; it can be installed from the released Python wheel or from source, with SciPy required when variable-timescale control is enabled.

Controllers can be configured through the command-line interface (CLI), the Python application programming interface (API), or JSON configuration files. For example, CV-MP with variable decision intervals can be run on an existing SUMO scenario via:

\begin{lstlisting}[basicstyle=\small\ttfamily,breaklines=true,showstringspaces=false,nolol]
sumo-mp scenario.sumocfg --pressure cv-mp --timescale variable
\end{lstlisting}

The mathematical components of Section~\ref{sec:framework} can be combined directly through configuration. Listing~\ref{lst:mp_configuration} shows a composite MP controller pairing CV-MP traffic states with upstream passenger weighting, effective service estimation, and variable decision intervals.

\begin{lstlisting}[language=Python,basicstyle=\small\ttfamily,breaklines=true,showstringspaces=false,caption={Configuring a composite MP controller using built-in software modules.},label={lst:mp_configuration}]
from sumo_mp import MPController

controller = MPController(
    "scenario.sumocfg",
    pressure="cv-mp",
    observation="all",
    vehicle_weighting="passengers",
    vehicle_weight_scope="upstream",
    service_model="effective",
    timescale="variable",
)
controller.run()
\end{lstlisting}

The \texttt{run()} method manages the simulation lifecycle directly, whereas \texttt{initialize()}, \texttt{update()}, and \texttt{close()} support integration into an externally managed simulation loop.

Beyond built-in configurations, SUMO-MP provides standardized extension interfaces for custom control components, exposing structured traffic observations and intermediate control quantities to user-defined functions. For instance, researchers can implement an alternative movement pressure model while retaining the existing network representation, traffic observation, service estimation, and signal execution modules. Table~\ref{tab:extension_interfaces} summarizes the main extension interfaces and representative research applications.

\begin{table}[H]
\centering
\caption{Extension interfaces and potential research applications in SUMO-MP.}
\label{tab:extension_interfaces}
\small
\setlength{\tabcolsep}{4pt}
\begin{tabular}{@{}p{0.25\linewidth}p{0.35\linewidth}p{0.35\linewidth}@{}}
\toprule
Mathematical component & Python interface & Potential applications \\
\midrule
Traffic state & \texttt{upstream\_estimator}, \texttt{downstream\_estimator} & State estimation and data fusion \\
Vehicle state function & \texttt{upstream\_weight}, \texttt{downstream\_weight} & Alternative state representations \\
Vehicle priority & \texttt{vehicle\_weight} & Transit and multimodal priorities \\
Turning proportions & \texttt{turning\_estimator} & Turning estimation and prediction \\
Movement pressure & \texttt{pressure\_model} & Robust and privacy-aware MP \\
Movement service & \texttt{service\_estimator}, \texttt{service\_modifiers} & Data-driven service estimation \\
Arrival rate & \texttt{arrival\_estimator} & Demand estimation for variable timescales \\
Candidate phases & \texttt{phase\_filters} & Learning-assisted phase screening \\
\bottomrule
\end{tabular}
\end{table}

Versioned releases, explicit controller configurations, fixed random seeds, and automated test suites support reproducible experimentation \cite{barker2022fair,sandve2013rules,wilson2017practices}. Configurable diagnostic records expose intermediate control quantities, allowing researchers to trace how traffic observations translate into signal decisions. These capabilities underpin the benchmark suite presented in Section~\ref{sec:benchmarking}.

\section{Deployment and Reproducible Benchmarking}
\label{sec:benchmarking}

The benchmark evaluation examines how SUMO-MP supports deploying, comparing, and extending MP traffic signal control methods within a common simulation environment. The experiments compare representative MP formulations across different networks, quantify the sensitivity of performance to modeling and implementation choices, and illustrate how control components can be composed for distinct operational objectives.

\begin{figure}[H]
\centering
\includegraphics[width=0.8\linewidth]{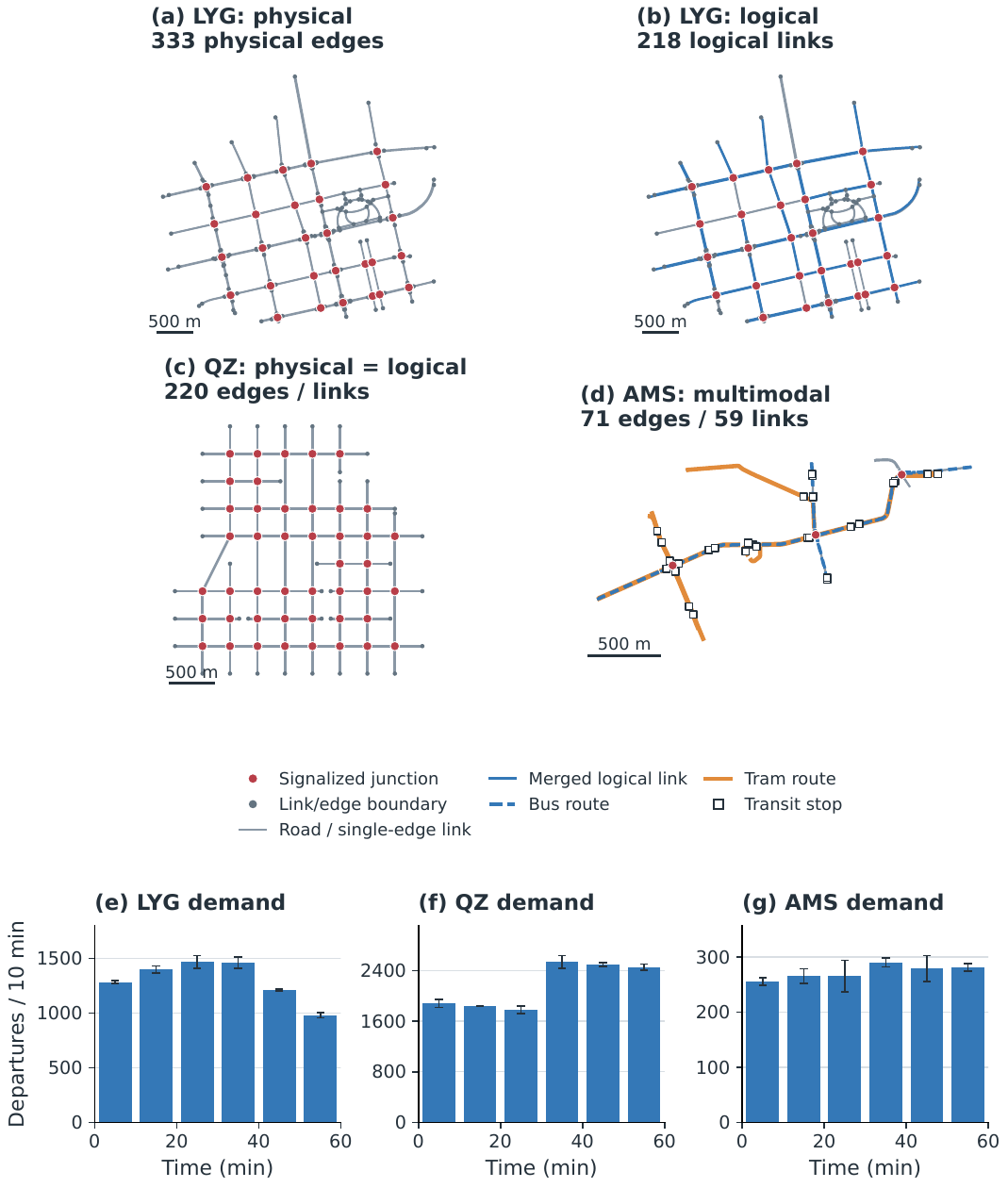}
\caption{Benchmark networks and scheduled vehicle demand. (a) Physical and (b) logical representation of Lianyungang (LYG); (c) Qinzhou (QZ), where physical and logical representations coincide; (d) Amsterdam (AMS) with bus and tram routes and transit stops; (e)--(g) scheduled vehicle departures in 10-min intervals.}
\label{fig:benchmark_networks}
\end{figure}

\subsection{Deployment on benchmark networks and experimental settings}
\label{sec:benchmark_settings}

Three microscopic SUMO scenarios are used to evaluate SUMO-MP across distinct network topologies and traffic compositions (Fig.~\ref{fig:benchmark_networks}). The Lianyungang (LYG) network in China includes 28 signalized intersections with heterogeneous geometry, including lane-count transitions and channelized turning lanes. The Qinzhou (QZ) network in China contains 45 signalized intersections with a more regular street layout. The Amsterdam (AMS) corridor, adopted from the Transit-MP study \cite{tan2027transitmp}, comprises three signalized intersections serving mixed car, bus, and tram traffic.

SUMO-MP automatically builds the logical network and initializes movement and phase service models for each scenario. As shown in Fig.~\ref{fig:benchmark_networks}(a)--(d), the 333 physical edges in LYG are consolidated into 218 logical links, the 220 physical edges in QZ map one-to-one to logical links, and the 71 physical edges in AMS are aggregated into 59 logical links. Listing~\ref{lst:benchmark_deployment} shows how the same CV-MP controller is deployed on different networks by changing only the scenario configuration path.

\begin{lstlisting}[basicstyle=\small\ttfamily,breaklines=true,showstringspaces=false,caption={Command-line deployment of CV-MP on two benchmark networks.},label={lst:benchmark_deployment}]
sumo-mp networks/lyg/seed1.sumocfg --pressure cv-mp
sumo-mp networks/qinzhou/seed1.sumocfg --pressure cv-mp
\end{lstlisting}

All scenarios use time-varying synthetic traffic demand over a common 3,600-s evaluation horizon starting from an empty network, with AMS also including scheduled bus and tram services. Three demand realizations are generated per network, yielding mean scheduled vehicle counts of 7,799 in LYG, 12,991 in QZ, and 1,638 in AMS (Fig.~\ref{fig:benchmark_networks}(e)--(g)). All controllers tested on the same network and realization share identical departure schedules and routes.

The experimental design comprises 37 network--configuration combinations evaluated across three demand realizations, totaling 111 simulation runs. LYG and QZ support cross-network benchmarking and variable-timescale evaluation, LYG additionally hosts component-level sensitivity tests, and AMS evaluates multimodal component composition. Table~\ref{tab:benchmark_configurations} summarizes the experimental matrix, with reference configurations shared across comparisons.

\begin{table}[t]
\centering
\caption{Experimental matrix. Each entry denotes the number of simulation runs across three demand realizations.}
\label{tab:benchmark_configurations}
\small
\setlength{\tabcolsep}{6pt}
\begin{tabular}{@{}lrrrr@{}}
\toprule
Experimental group & LYG & QZ & AMS & Total \\
\midrule
Representative MP formulations & 15 & 15 & -- & 30 \\
Spatial representation & 6 & -- & -- & 6 \\
Turning proportion estimation & 18 & -- & -- & 18 \\
Service rate estimation & 3 & -- & -- & 3 \\
Service weighting & 3 & -- & -- & 3 \\
Partial observation & 6 & -- & -- & 6 \\
Variable decision timescales & 9 & 9 & -- & 18 \\
Downstream storage correction & 3 & -- & -- & 3 \\
Multimodal control & -- & -- & 24 & 24 \\
\midrule
Total & 63 & 24 & 24 & 111 \\
\bottomrule
\end{tabular}
\end{table}

All experiments are conducted using SUMO~1.26.0 and SUMO-MP~v1.0.7. Table~\ref{tab:benchmark_parameters} lists the shared simulation and control settings. Unless noted otherwise, controllers use automatic logical network construction, full vehicle observation, historical link-based turning proportions, total-service weighting, and a fixed 15-s decision interval. Effective service estimation enables head-vehicle adjustment, discharge feedback, and receiving-space correction. Partial-observation tests use nested vehicle samples at penetration rates of 50\% and 20\%.

\begin{table}[t]
\centering
\caption{Common simulation and control settings.}
\label{tab:benchmark_parameters}
\small
\begin{tabular}{@{}ll@{}}
\toprule
Parameter & Value \\
\midrule
Simulation step & 1~s \\
Demand duration / evaluation horizon ($H$) & 3,600 / 3,600~s \\
Fixed decision interval ($T_n^0$) & 15~s \\
Variable decision interval ($T_{\min}$--$T_{\max}$) / grid & 5--60~s / 1~s \\
Variable-timescale (VT) parameters ($\kappa$, load cap $\bar{\rho}$) & 1.6, 0.9 \\
Yellow / red clearance duration & 3 / 1~s \\
Equivalent switching loss ($I_n, I_n^{\mathrm{sel}}$) & 3.5~s \\
Nominal lane saturation flow ($c_\ell$) & 1,800~veh/h (0.5~veh/s) \\
Arrival / turning estimation window ($H_\lambda,H_r$) & 300 / 300~s \\
Minimum green duration ($g_n^{\min}$) & 1~s \\
Vehicle observation & 100\% (50\%, 20\% in subset tests) \\
Jam density / usable storage fraction & 0.15~veh/m / 0.9 \\
Demand realizations & 3 \\
\bottomrule
\end{tabular}
\end{table}

Control performance is primarily measured by the mean accumulated delay per scheduled vehicle at evaluation horizon $H$. Let $\mathcal{V}$ denote the set of scheduled vehicles and $\mathcal{V}_{\mathrm{in}}\subseteq\mathcal{V}$ the subset that enters the network by $H$. Mean delay is defined as
\[
\bar{d}=\frac{\sum_{v\in\mathcal{V}_{\mathrm{in}}}(\ell_v+d_v)+\sum_{v\in\mathcal{V}\setminus\mathcal{V}_{\mathrm{in}}}(H-t_v^{\mathrm{dep}})}{|\mathcal{V}|},
\]
where $\ell_v$ is the accumulated SUMO time loss, $d_v$ is the departure delay, $t_v^{\mathrm{dep}}$ is the scheduled departure time of vehicle $v$, and $|\mathcal{V}|$ is the total number of scheduled vehicles. The first term accounts for vehicles that have entered the network (including unfinished trips), and the second term accounts for vehicles still waiting to enter.

Trip completion rate, defined as the percentage of scheduled vehicles reaching their destinations by $H$, serves as a complementary metric. In multimodal experiments, delay is also evaluated per vehicle class and aggregated using prescribed passenger occupancies of 2 for cars and 20 for buses and trams. Results are reported as the mean and sample standard deviation across the three demand realizations, with percentage changes computed relative to the reference means. The accompanying benchmark repository provides all network and demand files, controller configurations, reference outputs, and scripts to reproduce the experiments and regenerate the figures.

\subsection{Reproducible benchmarking of MP formulations}
\label{sec:benchmark_variants}

The shared simulation infrastructure enables direct comparison of different MP formulations under identical network, demand, and operational settings. Five representative fixed-timescale configurations are evaluated: Q-MP, Halt-Q-MP, WQ-MP, PW-MP, and CV-MP, matching the state representations in Section~\ref{sec:pressure_formulation}. Q-MP, Halt-Q-MP, and WQ-MP use nominal service rates, whereas PW-MP and CV-MP use effective service estimates. All five share the same logical network, observation module, turning estimation, and signal execution logic.

\begin{table}[H]
\centering
\caption{Performance of representative fixed-timescale MP configurations. Delay is the mean $\pm$ sample standard deviation (s/veh); completion is the mean percentage of scheduled vehicles completing their trips.}
\label{tab:benchmark_fixed}
\small
\setlength{\tabcolsep}{4pt}
\begin{tabular}{@{}llrrrr@{}}
\toprule
& & \multicolumn{2}{c}{LYG} & \multicolumn{2}{c}{QZ} \\
\cmidrule(lr){3-4}\cmidrule(lr){5-6}
Method & Service & Delay & Completion & Delay & Completion \\
\midrule
Q-MP & Nominal & $333.78\pm1.41$ & 85.41\% & $200.80\pm4.18$ & 84.56\% \\
Halt-Q-MP & Nominal & $175.98\pm4.83$ & 91.21\% & $162.56\pm3.73$ & 85.83\% \\
WQ-MP & Nominal & $297.77\pm9.25$ & 87.36\% & $176.47\pm2.51$ & 85.57\% \\
PW-MP & Effective & $191.89\pm6.29$ & 90.25\% & $153.05\pm3.73$ & 86.38\% \\
CV-MP & Effective & $154.75\pm5.47$ & 92.09\% & $148.57\pm3.51$ & 86.96\% \\
\bottomrule
\end{tabular}
\end{table}

Table~\ref{tab:benchmark_fixed} shows substantial differences in both relative rankings and gain magnitudes across the two networks. CV-MP achieves the lowest mean delay and highest trip completion rate on both networks, cutting mean delay relative to Q-MP by 53.6\% on LYG and 26.0\% on QZ. Among nominal-service controllers, Halt-Q-MP consistently outperforms Q-MP and WQ-MP, reflecting the benefit of isolating halted vehicles from moving traffic in these scenarios.

Relative advantages are also network-dependent: Halt-Q-MP outperforms PW-MP on LYG, whereas the reverse holds on QZ. Furthermore, performance spreads across controllers are markedly wider on LYG than on QZ, indicating that configuration choices are particularly consequential on the more heterogeneous LYG network. Because each benchmark configuration combines a specific state representation with a service model, the next subsection isolates how individual modeling choices contribute to these differences.

\subsection{Sensitivity to modeling and implementation choices}
\label{sec:benchmark_implementation}

\begin{figure}[H]
\centering
\includegraphics[width=0.8\linewidth]{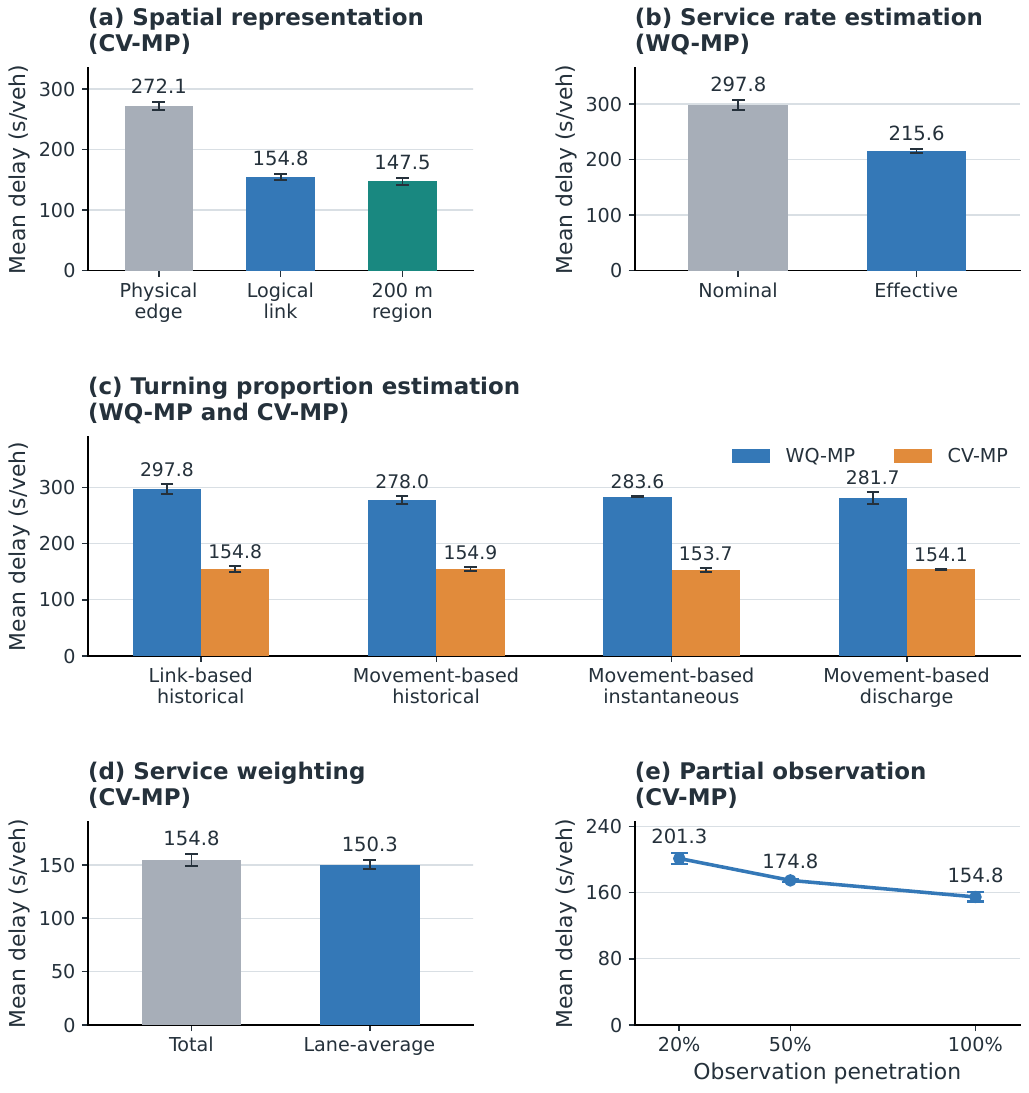}
\caption{Sensitivity to modeling and implementation choices on LYG: (a) spatial representation and observation extent for CV-MP; (b) service estimation for WQ-MP; (c) turning proportion estimation for WQ-MP and CV-MP; (d) service weighting for CV-MP; and (e) vehicle observation penetration for CV-MP. Error bars indicate sample standard deviations across three realizations.}
\label{fig:benchmark_implementation}
\end{figure}

MP control performance depends not only on the pressure equation itself, but also on how traffic states and service capabilities are modeled in the operational network. To quantify these effects, individual components of the reference controllers are varied on LYG while holding all other settings and demand realizations fixed. Figure~\ref{fig:benchmark_implementation} summarizes the resulting changes in delay.

\textit{Spatial representation.} The spatial unit used for state aggregation strongly affects CV-MP performance. Replacing physical edges with automatically constructed logical links lowers mean delay from 272.13 to 154.75~s/veh, a 43.1\% reduction (Fig.~\ref{fig:benchmark_implementation}(a)), by capturing approaching queues beyond short individual edges. Limiting the observation region within logical links to 200~m yields an additional 4.7\% delay reduction, underscoring the importance of both logical link aggregation and observation extent.

\textit{Service rate estimation.} Movement service modeling can substantially alter control performance without changing the pressure function. Replacing nominal service rates with effective service estimates reduces WQ-MP delay from 297.77 to 215.57~s/veh, a 27.6\% decrease (Fig.~\ref{fig:benchmark_implementation}(b)), as phase evaluation reflects realizable discharge under prevailing traffic conditions.

\textit{Turning proportion estimation.} The impact of turning estimation varies by controller (Fig.~\ref{fig:benchmark_implementation}(c)). Relative to historical link-based estimation, the three movement-based methods reduce WQ-MP delay by 4.8--6.6\%, with historical movement-based estimation achieving the lowest mean delay. For CV-MP, however, the corresponding changes remain below 1\% in magnitude, showing that the value of turning estimation depends on the pressure and service models with which it is paired.

\textit{Service weighting.} Adjusting how movement capacities enter phase evaluation also affects performance (Section~\ref{sec:service_formulation}). Switching CV-MP from total-service to lane-average weighting lowers mean delay from 154.75 to 150.32~s/veh, a 2.9\% reduction (Fig.~\ref{fig:benchmark_implementation}(d)), without altering the pressure definition or service estimates.

\textit{Partial observation.} Reduced sensing availability directly impacts observation-dependent components. Lowering vehicle observation penetration from 100\% to 50\% and 20\% raises mean CV-MP delay from 154.75 to 174.78 (+12.9\%) and 201.27~s/veh (+30.1\%), respectively (Fig.~\ref{fig:benchmark_implementation}(e)), quantifying sensitivity to partial observability within the same controller implementation.

Overall, these ablations confirm that different operational implementations of the same MP formulation can yield widely divergent delays. Reporting component specifications explicitly is therefore essential for reproducible benchmarking, while the unified framework allows individual modeling choices and their interactions to be examined systematically.

\subsection{Composability of MP control components}
\label{sec:benchmark_composability}

The unified framework allows existing MP components to be recombined into alternative control strategies. Two sets of experiments illustrate this capability by integrating variable decision timescales and multimodal priority mechanisms.

\textit{Variable decision timescales.} The variable-timescale module is paired with WQ-MP, PW-MP, and CV-MP while keeping each controller's pressure and service models unchanged. Across both networks, mean executed decision intervals decrease from the fixed 15~s to roughly 10.2--10.5~s (Table~\ref{tab:benchmark_vt}).

\begin{table}[t]
\centering
\caption{Composition with variable decision timescales. Delay is the mean $\pm$ sample standard deviation (s/veh). Changes are relative to the corresponding fixed configuration in Table~\ref{tab:benchmark_fixed}; intervals are mean executed decision intervals (s).}
\label{tab:benchmark_vt}
\small
\setlength{\tabcolsep}{4pt}
\begin{tabular}{@{}lrrrrrr@{}}
\toprule
& \multicolumn{3}{c}{LYG} & \multicolumn{3}{c}{QZ} \\
\cmidrule(lr){2-4}\cmidrule(lr){5-7}
Method & Delay & Change & Interval & Delay & Change & Interval \\
\midrule
VT-WQ-MP & $292.66\pm5.52$ & $-1.72$\% & 10.19 & $173.08\pm5.93$ & $-1.92$\% & 10.48 \\
VT-PW-MP & $193.35\pm11.46$ & $+0.76$\% & 10.27 & $139.35\pm5.50$ & $-8.95$\% & 10.53 \\
VT-CV-MP & $157.05\pm7.42$ & $+1.48$\% & 10.33 & $138.35\pm4.83$ & $-6.88$\% & 10.51 \\
\bottomrule
\end{tabular}
\end{table}

\begin{figure}[H]
\centering
\includegraphics[width=0.8\linewidth]{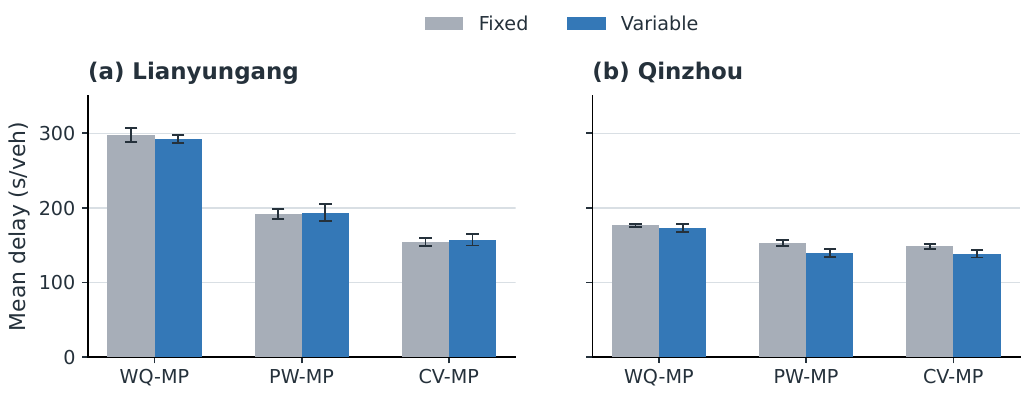}
\caption{Mean accumulated delay under fixed and variable decision timescales for three MP configurations on (a) LYG and (b) QZ. Error bars indicate sample standard deviations.}
\label{fig:benchmark_composition}
\end{figure}

The impact of adaptive decision intervals depends on both the network and the base controller (Fig.~\ref{fig:benchmark_composition}). On QZ, all three variants reduce mean delay, with VT-PW-MP achieving the largest gain of 9.0\%. On LYG, changes are minor, spanning from a 1.7\% reduction to a 1.5\% increase, even though both networks produce similar mean executed intervals.

Variable decision timescales can also be combined with downstream storage constraints. Enabling storage correction in VT-CV-MP on LYG slightly shortens the mean executed interval from 10.33 to 10.17~s, with storage constraints binding in approximately 6.2\% of decisions, while mean delay increases from $157.05\pm7.42$ to $166.87\pm10.30$~s/veh. This illustrates the trade-off between minimizing aggregate delay and explicitly restricting inflows under finite downstream storage.

\textit{Multimodal traffic control.} On the AMS corridor, multimodal priority components are added incrementally to WQ-MP and CV-MP. The density-based family extends WQ-MP with upstream-mean occupancy weighting (OCC) and stop-aware transit eligibility (eOCC). The travel-time-based family starts from CV-MP and sequentially introduces symmetric occupancy weighting (Symmetric-CV-MP), upstream-only weighting (Priority-CV-MP), stop-aware eligibility (Transit-MP), and distance-based eligibility (Transit-MP-Distance). All variants use fixed 15-s decision intervals and identical prescribed occupancies; the distance-based variant sets the transit eligibility distance to the travel distance over one decision horizon at the lane speed limit.

\begin{table}[t]
\centering
\caption{Multimodal performance on AMS. Entries are mean accumulated delays (s/veh), except the final column, which is the occupancy-weighted delay proxy (s per unit of prescribed occupancy weight). Class-specific variability is shown in Fig.~\ref{fig:benchmark_multimodal}.}
\label{tab:benchmark_multimodal}
\small
\setlength{\tabcolsep}{4pt}
\begin{tabular}{@{}lrrrrr@{}}
\toprule
Method & All vehicles & Car & Bus & Tram & Occ.-weighted \\
\midrule
WQ-MP & 254.08 & 256.38 & 179.45 & 215.97 & 239.27 \\
OCC & 279.97 & 287.54 & 85.45 & 95.43 & 231.24 \\
eOCC & 261.59 & 269.49 & 68.23 & 58.56 & 210.80 \\
\midrule
CV-MP & 188.21 & 193.40 & 63.34 & 52.54 & 154.87 \\
Symmetric-CV-MP & 218.45 & 225.67 & 46.73 & 27.11 & 172.00 \\
Priority-CV-MP & 212.88 & 220.12 & 40.43 & 21.66 & 166.33 \\
Transit-MP & 189.16 & 195.45 & 38.48 & 23.68 & 148.70 \\
Transit-MP-Distance & 188.17 & 194.56 & 35.62 & 19.37 & 147.06 \\
\bottomrule
\end{tabular}
\end{table}

\begin{figure}[H]
\centering
\includegraphics[width=0.8\linewidth]{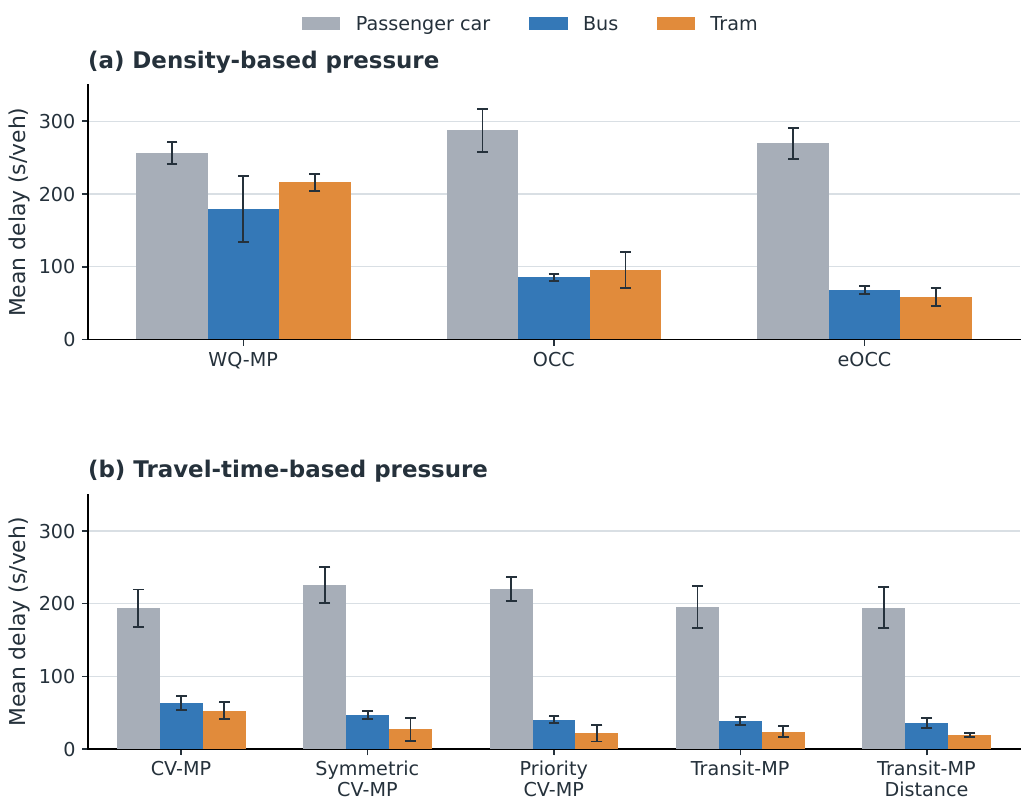}
\caption{Class-specific mean accumulated delay on AMS for (a) density-based and (b) travel-time-based MP configurations. The configurations progressively combine vehicle-priority weights, their application scope, and transit eligibility. Error bars indicate sample standard deviations.}
\label{fig:benchmark_multimodal}
\end{figure}

In the density-based family, occupancy weighting and transit eligibility jointly shape multimodal outcomes (Fig.~\ref{fig:benchmark_multimodal}(a) and Table~\ref{tab:benchmark_multimodal}). Relative to WQ-MP, OCC lowers bus and tram delays by 52.4\% and 55.8\%, respectively, at the cost of higher car delay. Adding stop-aware eligibility in eOCC cuts bus and tram delays by a further 20.2\% and 38.6\% relative to OCC while also reducing car delay, highlighting the importance of accounting for transit stop readiness when granting priority.

The travel-time-based family shows how priority scope and transit eligibility govern the delay distribution across modes (Fig.~\ref{fig:benchmark_multimodal}(b)). Symmetric occupancy weighting reduces bus and tram delays relative to CV-MP but increases car delay. Restricting priority weighting to upstream states (Priority-CV-MP) improves performance across all three modes compared with symmetric weighting, and adding stop-aware eligibility (Transit-MP) removes most of the car-delay penalty, restoring overall vehicle delay close to unweighted CV-MP.

Adding distance-based eligibility improves transit service further: compared with Transit-MP, Transit-MP-Distance reduces bus and tram delays by 7.4\% and 18.2\%, respectively. Relative to unweighted CV-MP, Transit-MP-Distance lowers bus and tram delays by 43.8\% and 63.1\% while keeping overall vehicle delay virtually unchanged, with car delay rising by only 0.6\% and the occupancy-weighted delay proxy dropping by 5.0\%.

Together, the timing and multimodal experiments show how new MP controllers can be assembled from existing mathematical components within one software infrastructure, enabling systematic evaluation of component contributions across diverse operational goals.

\section{Discussion}
\label{sec:discussion}

\subsection{Transparency and reproducibility in MP research}
\label{sec:discussion_reproducibility}

The growing diversity of MP formulations calls for fuller specification of traffic signal controllers in published studies. As the benchmark experiments show, control performance depends not only on the movement pressure equation, but also on how traffic states, turning proportions, and service capabilities are represented in the operational network. Reporting these modeling choices alongside mathematical formulations and experimental scenarios is therefore essential for reproducible MP research.

The unified mathematical framework offers a common vocabulary for describing MP controllers, while SUMO-MP translates those descriptions into executable implementations. Researchers can reproduce a controller through explicit component configurations and inspect its internal behavior via diagnostic logs. Paired with the accompanying benchmark suite, these capabilities support transparent evaluation and comparative research \cite{sandve2013rules,wilson2017practices,smith2016citation,ault2021resco,riehl2025reproducibility}.

\subsection{Accessibility and modular methodological development}
\label{sec:discussion_reusability}

SUMO-MP also lowers the barrier to adopting MP control in transportation studies beyond standalone signal timing. Automatic logical network construction and configurable controllers allow established MP methods to serve as adaptive baselines in existing SUMO scenarios, enabling researchers to study interactions between signal control and complementary strategies such as dynamic routing or connected vehicle control within a single simulation environment.

At the methodological level, the modular architecture supports component-oriented innovation. For example, a traffic-state estimator designed for partial connected-vehicle penetration can be tested across multiple pressure formulations, while a new service model can be paired with alternative priority or timing rules. As seen in the variable-timescale and multimodal experiments, existing components can be recombined to address new operational objectives without re-implementing the underlying simulation and execution logic. Advances developed for one controller can thus be shared and reused across the broader MP family.

\subsection{Limitations and future development}
\label{sec:discussion_limitations}

The current implementation targets microscopic traffic simulation in SUMO. Extending the framework toward field deployment will require accounting for real-world sensing imperfections, including measurement noise, communication delays, and heterogeneous data availability. The existing extension interfaces provide a starting point for integrating additional sensor inputs and developing state-estimation methods suited to field conditions.

Component composability also raises open theoretical questions. Further analytical work is needed to characterize the stability and performance of composite controllers and identify conditions under which the theoretical guarantees of individual components carry over when combined.

On the software side, future releases can expand support to cyclic phase constraints \cite{levin2020cyclic}, pedestrian-aware control \cite{liu2024pedestrian}, regional perimeter control \cite{liu2024nmp}, and decentralized signal coordination \cite{ahmed2025cmp}. Expanding the open benchmark suite and encouraging community contributions will further broaden the range of traffic environments and control problems supported by SUMO-MP.

\section{Conclusions}
\label{sec:conclusions}

This study presented SUMO-MP, an open-source framework unifying the mathematical formulation and software implementation of max-pressure traffic signal control in SUMO. By expressing diverse MP methods through configurable mathematical components, the package supports direct deployment on existing road networks and provides standardized interfaces for developing new control mechanisms.

Across 111 benchmark simulation runs on three real-world networks, the experiments confirmed that operational modeling choices have a major impact on MP performance. On Lianyungang, automatic logical network construction lowered CV-MP delay by 43.1\% relative to physical-edge aggregation, while effective service estimation lowered WQ-MP delay by 27.6\% relative to nominal service rates. Component composition experiments further illustrated how variable decision timescales and multimodal priorities can be integrated within the same infrastructure: on the Amsterdam corridor, combining upstream occupancy weighting with stop- and distance-based transit eligibility cut bus and tram delays by 43.8\% and 63.1\% relative to unweighted CV-MP without degrading overall vehicle delay.

Together with its openly available benchmark repository, SUMO-MP provides a transparent, extensible research infrastructure for deploying, auditing, and advancing MP traffic signal control.

\section*{CRediT authorship contribution statement}
\textbf{Chaopeng Tan}: Conceptualization, Methodology, Software, Validation, Formal analysis, Investigation, Resources, Data curation, Writing -- original draft, Writing -- review \& editing, Visualization. \textbf{Qiongdan Hu}: Software, Validation, Writing -- original draft, Writing -- review \& editing. \textbf{Meng Wang}: Methodology, Resources, Writing -- original draft, Writing -- review \& editing.

\section*{Declaration of competing interest}
The authors declare that they have no known competing financial interests or personal relationships that could have appeared to influence the work reported in this paper.

\section*{Funding}
% If funded, replace the sentence below with:
% This work was supported by [Funding Agency] [grant number xxxx].
This research did not receive any specific grant from funding agencies in the public, commercial, or not-for-profit sectors.

\section*{Data and code availability}
The SUMO-MP Python package, documentation, and automated tests are available on GitHub (\url{https://github.com/TANCP1995/SUMO-MP}) and archived on Zenodo (\url{https://doi.org/10.5281/zenodo.24838006}, all versions). The experiments use release v1.0.7. The accompanying SUMO-MP-benchmark repository (\url{https://github.com/TANCP1995/SUMO-MP-benchmark}) contains the three SUMO scenarios, synthetic demand realizations, configurations for all 111 experiments, reproduction scripts, reference results, and figure-generation code.

\section*{Declaration of generative AI and AI-assisted technologies in the manuscript preparation process}
During the preparation of this work, the authors used ChatGPT and Gemini in order to improve language clarity and readability. After using these tools/services, the authors reviewed and edited the content as needed and take full responsibility for the content of the published article.

\bibliography{references}

\end{document}